\documentclass[a4paper,12pt]{article}
\usepackage[british]{babel}
\usepackage{amsmath}
\usepackage{amssymb}
\usepackage{amsthm}
\usepackage{mathtools}

\usepackage{cite}

\usepackage{booktabs}

\usepackage{esint}

\usepackage{mathrsfs}
\usepackage{bbm}

\usepackage{color}

\makeatletter
\let\my@saved@original@eqref\eqref 
\renewcommand*{\eqref}[1]{
  \begingroup
    \let\normalfont\relax
    \my@saved@original@eqref{#1}
  \endgroup
}
\makeatother
\makeatletter
\renewcommand*\env@matrix[1][r]{\hskip -\arraycolsep
  \let\@ifnextchar\new@ifnextchar
  \array{*\c@MaxMatrixCols #1}}
\makeatother

\newcommand{\ord}[1]{\mathcal{O}\left(#1\right)}

\newcommand{\e}{\mathrm{e}}

\newcommand{\eps}{\varepsilon}
\newcommand{\norm}[2]{\|{#1}\|_{#2}}

\newcommand{\bignorm}[2]{\left\| {#1} \right\|  _{#2}}

\newcommand{\Z}{\mathbb{Z}}

\newcommand{\R}{\mathbb{R}}

\newcommand{\K}{\mathbb{K}}

\newcommand{\lrarrow}{\quad\Leftrightarrow\quad}

\newcommand{\qmbox}[1]{\quad\mbox{#1}\quad}

\newcounter{tmp}
\newcommand{\makeballnumber}[1]{\setcounter{tmp}{\theenumi}%
\setcounter{enumi}{#1}%
\leavevmode \csname beamer@@tmpl@enumerate item\endcsname%
\setcounter{enumi}{\thetmp}}
\newcommand{\makeball}{\leavevmode \csname beamer@@tmpl@itemize item\endcsname}

\renewcommand{\i}{\mathbf{i}}

\definecolor{seb}{rgb}{0.9,0,0}

\newcommand{\ds}{\,\mathrm{d}s}
\newcommand{\dt}{\,\mathrm{d}t}

\newcommand{\dx}{\,\mathrm{d}x}

\usepackage{microtype}
\usepackage{pgfplots}
\pgfplotsset{compat=1.9}
\usepackage[hidelinks]{hyperref}
\hypersetup{
  pdftitle={Convection-diffusion problems with multiple shifts},
  pdfauthor={Sebastian Franz},
  pdfkeywords={singular perturbation, spatial shifts, layer-adapted meshes, finite elements}
}

\title{Convection--diffusion problems with multiple shifts}
\author{Sebastian Franz\thanks{Institute of Scientific Computing,
  Technische Universit\"at Dresden, Germany.\\
  \texttt{sebastian.franz@tu-dresden.de}}}
\date{\today}

\renewcommand{\K}{\mathcal{K}}

\theoremstyle{plain}
\newtheorem{theorem}{Theorem}[section]
\newtheorem{lemma}[theorem]{Lemma}
\newtheorem{remark}[theorem]{Remark}

\newcommand{\revision}[1]{{#1}}

\begin{document}
  \maketitle
  \begin{abstract}
    We consider a singularly perturbed convection--diffusion problem with
    \revision{variable coefficients and} finitely many spatial shifts in the
    reaction term. By mapping equal
    subintervals to a common reference interval, we obtain a local system
    with transmission conditions. Under a spectral condition on the
    reduced transmission matrix, we derive an exact decomposition into
    a regular part, an outflow layer and weak interior layers. We
    identify the leading profiles of the interior layers and a condition
    under which they vanish. Under a coercivity assumption, the conforming
    Galerkin method of degree $p$ converges in the energy norm uniformly
    in the diffusion parameter. A common mesh condition gives order
    $N^{-p}$ on Bakhvalov and Bakhvalov--Shishkin meshes
    \revision{(with additional subdivision of the latter where necessary)}, and order
    $(N^{-1}\ln N)^p$ on Shishkin meshes. Two numerical examples illustrate
    the layer structure and the convergence estimates.
  \end{abstract}



\section{Introduction}

  Let $h>0$ and let $m\geq 2$ be an integer. We set $\Omega=(0,mh)\subset\R$.
  We fix a finite non-empty set $\K\subset\Z\setminus\{0\}$ and consider
  the convection--diffusion problem with multiple shifts on $\Omega$,
  \begin{subequations}\label{eq:scalar}
    \begin{equation}
       -\eps_{\mathrm{phys}} u''(s)-b(s)u'(s)+a_0(s)u(s)+\sum_{k\in\K}a_k(s)u(s+kh)=f(s),
    \end{equation}
    where $b,a_k\colon\Omega\to\R$ for $k\in\K\cup\{0\}$, with
    $b\geq\beta>0$. The diffusion parameter is $0<\eps_{\mathrm{phys}}\ll1$
    and $f$ is the right-hand side. For a given function $\eta$ we prescribe
    the exterior values
    \begin{equation}
      u(s)=\eta(s),\qquad s\notin\Omega,
    \end{equation}
  \end{subequations}
  and require the interior traces to satisfy $u(0)=\eta(0)$ and $u(mh)=\eta(mh)$.
  The shifts require exterior values only on a subset of
  $[h\min(0,\min\K),0]\;\cup\;[mh,mh+h\max(0,\max\K)]$.

  \revision{Thus all shifts are integer multiples of the fixed cell length $h$.}
  We keep $h$, $m$ and $\K$ fixed as the perturbation parameter tends to zero.
  We rewrite the scalar problem~\eqref{eq:scalar} as a system. We subdivide
  $\Omega$ into cells $I_i=((i-1)h,ih)$ and consider the problem on each cell.
  At every interior cell boundary, we require the transmission conditions
  \[
    \lim_{s\uparrow ih}u(s)=\lim_{s\downarrow ih}u(s),\qquad
    \lim_{s\uparrow ih}u'(s)=\lim_{s\downarrow ih}u'(s),\qquad 1\le i<m.
  \]
  We map each cell to $(0,1)$ by setting, for $x\in(0,1)$,
  \[
    s_i(x):=(i-1+x)h,\qquad v_i(x):=u(s_i(x)),\qquad
    \eps:=\eps_{\mathrm{phys}}/h^2,
  \]
  and collect all pieces of $u$ into a vector
  \[
    V:=(v_1,\ldots,v_m)^\top.
  \]
  On a cell $I_i$ the shifted value $u(s_i(x)+kh)$ is exactly $v_j(x)$
  for $j:=i+k\in\{1,\ldots,m\}$, while otherwise it is given by $\eta$.
  Thus \eqref{eq:scalar} becomes
  \begin{equation}\label{eq:ode}
    L_\eps V:=-\eps V''-B(x)V'(x)+C(x)V=G(x),\qquad 0<x<1,
  \end{equation}
  where, with $a_k:=0$ for $k\not\in \K\cup\{0\}$, $B:=\operatorname{diag}(b_i)$, $C:=(c_{ij})$ and $G:=(G_i)$ are given by
  \begin{align*}
    b_i(x)&:=b(s_i(x))/h,\qquad i\in\{1,\dots,m\},\\
    c_{ij}(x)&:=a_{j-i}(s_i(x)),\qquad i,j\in\{1,\dots,m\},\\
    G_i(x)&:=f(s_i(x))-\sum_{\substack{k\in\mathcal K\\i+k\notin\{1,\ldots,m\}}}
                              a_k(s_i(x))\eta(s_i(x)+kh),\qquad i\in\{1,\dots,m\}.
  \end{align*}
  With $g_L=\eta(0)$ and $g_R=\eta(mh)$ the folded conditions read
  \begin{equation}\label{eq:trans}
   v_1(0)=g_L,\quad v_m(1)=g_R,\qquad
   v_i(1)=v_{i+1}(0),\quad v_i'(1)=v_{i+1}'(0),\quad 1\leq i<m.
  \end{equation}
  We parametrise the interface values by endpoint data.
  For $t\in\R^{m-1}$, we define the endpoint insertion maps
  \[
    P_Lt=(0,t_1,\ldots,t_{m-1})^\top,\qquad
    P_Rt=(t_1,\ldots,t_{m-1},0)^\top.
  \]
  With $e_i$ denoting the $i$th coordinate vector in $\R^m$, we write the
  value conditions in \eqref{eq:trans} as
  \begin{equation}\label{eq:bc}
    V(0)=g_Le_1+P_Lt,\qquad V(1)=g_Re_m+P_Rt,
    \qquad t\in\R^{m-1}.
  \end{equation}
  The derivative matching condition is
  $P_R^\top V'(1)-P_L^\top V'(0)=0$ and determines the unknown
  interface values together with the differential equation.

  We call \eqref{eq:ode}, \eqref{eq:trans} the folded transmission problem.
  The differential equation holds on each open cell, and the traces of
  $u$ and $u'$ agree at the interfaces since $v_i'=hu'\circ s_i$.
  Conversely, joining the components of a folded solution gives a solution
  of the scalar problem with these transmission conditions.

  For smooth folded data the equations hold pointwise on the open cells.
  For bounded measurable $G$ we interpret them almost everywhere.
  The required smoothness of $B,C,G$ follows from the corresponding
  cellwise smoothness up to the endpoints of the coefficients, the
  forcing and the exterior data on the shifted cells.

  In the companion paper \cite{FranzGPT27a} we use the same folding procedure for a
  reaction--diffusion problem with multiple shifts. In the present
  problem the reduced equation is a first-order system. Its inflow
  condition and the value transmission conditions determine the
  reduced solution whenever the reduced transmission matrix is invertible.

  Brdar et al.~\cite{BFLRconv23} analyse the solution structure and
  Galerkin approximation for one negative shift. The analysis of
  \cite{BFRDuran24} treats the same type of shift on a repeated
  Dur\'an mesh. We allow several shifts of either sign and use
  the folded transmission conditions to determine the layer amplitudes.
  The reaction entries induced by shifting appear as off-diagonal entries
  of $C$, while convection remains diagonal. For comparison, in
  \cite{Linss09} local convection--diffusion systems coupled
  through the first derivative are analysed and numerically approximated
  with fitted upwind differences.
  In \cite{BFLRreact23} the authors study a spatial shift in the
  time-dependent reaction--diffusion setting, where the underlying
  layer scales and the role of the balanced norm differ.

  We use the Euclidean vector norm and its induced matrix norm.
  Unless otherwise specified, function norms refer to the reference
  interval $(0,1)$. We write $A\lesssim B$ if $A\leq cB$ with a constant
  independent of $\eps$, the mesh and the right-hand side. It may depend
  on $m,h$, the fixed polynomial degree, the coefficient bounds and the
  fixed grading parameters. We specify further dependencies where needed.

  In Section~\ref{sec:solutionDecomposition} we establish solvability
  and derive the solution decomposition. In Section~\ref{sec:analysis}
  we construct layer-adapted meshes and prove the Galerkin error estimate.
  Section~\ref{sec:numerics} presents two numerical examples.

\section{Solution decomposition}\label{sec:solutionDecomposition}
  \subsection{Solvability of the reduced problem}
  Its equation is $-BR_0'+CR_0=G$ and it retains $R_{0,m}(1)=g_R$
  and all value transmission conditions. The condition at the physical
  outflow endpoint $s=0$ and the derivative transmission conditions are
  recovered by the layer correction and the adjustment of the regular
  part. The lower bound on $b$ ensures that the diagonal matrix $B$ is invertible.

  \begin{theorem}[Solvability of the reduced problem]\label{thm:reduced-solvability}
    Let $m\geq 2$ and $q\geq 0$ be integers. We assume
    $B,C\in C^q([0,1];\R^{m\times m})$, where $B=\operatorname{diag}(b_i)$
    and $b_i(x)\geq b_*>0$ for all $i$ and $x$. Let $U$ solve the homogeneous reduced matrix-valued problem
    $U'=B^{-1}CU$ with initial condition $U(0)=I$. The reduced transmission problem
    \[
     -BR_0'+CR_0=G,\qquad
     R_{0,m}(1)=g_R,\qquad
     R_{0,i}(0)=R_{0,i-1}(1),\quad 2\leq i\leq m
    \]
    has a unique solution $R_0\in C^{q+1}([0,1];\R^m)$ for every
    $G\in C^q([0,1];\R^m)$ and $g_R\in\R$ if and only if
    \begin{equation}\label{eq:redmat}
       1\notin\sigma(K_{\rm tr}),\qmbox{where}
       K_{\rm tr}:=P_L^\top U(1)^{-1}P_R.
    \end{equation}
    In this case, we have the estimate
    \[
       \norm{R_0}{C^{q+1}}
       \lesssim \bigl(1+\norm{(I-K_{\rm tr})^{-1}}{2}\bigr)
                \bigl(\norm{G}{C^q}+|g_R|\bigr),
    \]
    where the implicit constant depends only on $m,q,b_*$ and upper
    bounds on the $C^q$ norms of $B$ and $C$.
  \end{theorem}

  \begin{proof}
    The first-order initial-value problem has a unique solution for any
    value specified at any point in $[0,1]$ due to continuity of $B^{-1}C$.
    In particular $U(x)$ is invertible throughout the interval, by uniqueness
    for the homogeneous equation.
    Let $Z$ solve the inhomogeneous problem $-BZ'+CZ=G$ with $Z(1)=g_Re_m$.
    Any solution with $R_{0,m}(1)=g_R$ has $R_0(1)=g_Re_m+P_Rt$ for
    some $t\in\R^{m-1}$, and uniqueness of the terminal-value problem gives
    the linear combination
    \[
       R_0(x)=Z(x)+U(x)U(1)^{-1}P_Rt.
    \]
    The interface conditions are equivalent to $P_L^\top R_0(0)=t$.
    Consequently they hold if and only if
    \[
      t = P_L^\top (Z(0)+U(0)U(1)^{-1}P_Rt)
        = P_L^\top (Z(0)+U(1)^{-1}P_Rt)
      \lrarrow
      (I-K_{\rm tr})t=P_L^\top Z(0).
    \]
    This identity gives existence and uniqueness for every $G,g_R$ when
    \eqref{eq:redmat} holds. If $1\in\sigma(K_{\rm tr})$, a nonzero vector
    in $\ker(I-K_{\rm tr})$ gives a nonzero solution for homogeneous data
    because $P_R$ is injective.
    In order to estimate $R_0$, let us start by integrating $Z'=B^{-1}(CZ-G)$ from $x$ to $1$.
    We obtain
    \[
      |Z(x)|\leq |g_R|+(1-x)\norm{B^{-1}G}{\infty} + \norm{B^{-1}C}{\infty}\int_x^1 |Z(s)|\ds.
    \]
    With the change of variable $\xi=1-x$, Gronwall's inequality, see \cite[Lemma 2.7]{Teschl12}, gives
    \[
      \norm{Z}{\infty}\leq \e^{\norm{B^{-1}C}{\infty}}\bigl(|g_R|+\norm{B^{-1}G}{\infty}\bigr).
    \]
    The same argument applied to $(U(x)U(1)^{-1})'=B^{-1}CU(x)U(1)^{-1}$ with
    arbitrary terminal vector $v$ gives
    \[
      \max_{0\leq x\leq 1}|U(x)U(1)^{-1}v|\leq \e^{\norm{B^{-1}C}{\infty}}|v|.
    \]
    Therefore, we have
    \[
       \norm{Z}{C^0}\lesssim\norm{G}{C^0}+|g_R|,\qquad
       \norm{U(\cdot)U(1)^{-1}}{C^0}\lesssim 1.
    \]
    By successive differentiation of the equations for $Z$ and $U(x)U(1)^{-1}$
    we obtain the bounds on the derivatives through order $q+1$. The bound
    \[
       |t|\leq \norm{(I-K_{\rm tr})^{-1}}{2}\norm{Z}{C^0}
    \]
    in the representation of $R_0$ proves the estimate.
  \end{proof}

  For constant coefficients, $U(1)^{-1}=\exp(-B^{-1}C)$.
  Also, for a family of coefficient matrices, the bound
  $\sigma_{\min}(I-K_{\rm tr})\geq\delta>0$ provides a uniform bound on
  $\norm{(I-K_{\rm tr})^{-1}}{2}$.

  \begin{remark}\label{rem:reduced-checks}
    In some cases the spectral condition \eqref{eq:redmat} can be checked easily.
    \begin{itemize}
      \item \textbf{Positive shifts.}
            If all shifts have $k>0$, then $C$ and $U(1)^{-1}$ are upper
            triangular, including for variable coefficients. For
            $1\leq i,j\leq m-1$ the entry $(K_{\rm tr})_{ij}$ is
            $(U(1)^{-1})_{i+1,j}$, which vanishes for $j\leq i$.
            Thus $K_{\rm tr}$ is strictly upper triangular and the spectral
            condition holds for arbitrary positive-shift coefficients and any
            diagonal reaction.
      \item \textbf{Small negative-shift coefficients.}
            Let $K_+$ be the transmission matrix obtained by retaining the diagonal
            reaction and all positive shifts. It is strictly upper triangular by the
            preceding argument. A sufficient condition for the full system is
            \begin{equation}\label{eq:small-negative}
             \bignorm{(I-K_+)^{-1}(K_{\rm tr}-K_+)}{}<1
            \end{equation}
            in any induced matrix norm.
            Continuous dependence of the reduced
            evolution on $B^{-1}C$ in the supremum norm gives
            \eqref{eq:small-negative} for sufficiently small negative-shift
            coefficients, with the admissible size depending on $B$ and the
            retained coefficients.
      \item \textbf{Coercivity.}
            For $B\in C^1$, with the physical convection coefficient $b$ continuous
            across the interfaces, another sufficient condition is
            \[
              C_s+B'/2\geq\gamma I, \quad\gamma>0,
            \]
            where $C_s=(C+C^\top)/2$. Indeed, testing the homogeneous reduced equation
            with $R_0$ gives
            \[
             0=\tfrac{1}{2} b_1(0)|R_{0,1}(0)|^2+
                   \int_0^1 R_0^\top(C_s+B'/2)R_0\dx
            \]
            and therefore $R_0=0$.
            Here $b_i(0)=b_{i-1}(1)$, so the interface terms cancel, and the term
            at the physical inflow endpoint vanishes by the homogeneous data.
    \end{itemize}
  \end{remark}

  {
  The spectral condition can fail even in a two-cell problem. For $m=2$, let
  \[
    B=I,\qquad C=\begin{pmatrix}0&0\\-c&0\end{pmatrix},\qquad c\in\R.
  \]
  Since $C^2=0$, we have $U(1)^{-1}=I-C$ and hence $K_{\rm tr}=c$.
  For $c=1$, the homogeneous reduced transmission problem has the nonzero
  solution $R_0(x)=(1,1-x)^\top$. Indeed, it satisfies both the reduced
  equation and the conditions $R_{0,2}(1)=0$ and $R_{0,2}(0)=R_{0,1}(1)$.
  For $c\neq1$, the inverse matching matrix has norm $|1-c|^{-1}$.
  }

  The one-shift analysis of \cite[Section 2]{BFLRconv23} constructs a strong outflow layer
  and a weak interior layer using asymptotic expansions. Here the exact layer part
  of the folded system gives both types of layer in the unfolded solution, including the cases of mixed
  shift directions and variable coefficients. The interior layers arise
  from derivative mismatches and coupling to the outflow layer.
  This is also a source of interior layers in local convection--diffusion problems with
  non-smooth forcing. For the elliptic setting and a fitted upwind discretisation, see \cite{GraciaORiordan25}.

  \subsection{Regular part and layer profiles}
  \begin{lemma}\label{lem:conv-regular}
    Let $r\geq 2$, $B,C\in C^{r-1}([0,1])$ with $B$ diagonal and
    $b_*:=\min_{i,x}b_i(x)>0$, and $G\in L^\infty(0,1;\R^m)$.
    We choose extensions of the data to $[-1,1]$ \revision{independently of $\eps$}. For $p\in\R^m$ let $R_{\eps,p}$
    solve $L_\eps R_{\eps,p}=G$ with $R_{\eps,p}(-1)=p$ and
    $R_{\eps,p}'(-1)=0$. Let $R_{0,p}$ solve the reduced equation
    with $R_{0,p}(-1)=p$. Then, on $[0,1]$ and for $0<\eps\leq 1$,
    \begin{align*}
     \norm{R_{\eps,p}}{W^{1,\infty}(0,1)}
       &\lesssim |p|+\norm{G}{L^\infty(0,1)},&
     \norm{R_{\eps,p}-R_{0,p}}{L^\infty(0,1)}
       &\lesssim \eps\bigl(|p|+\norm{G}{L^\infty(0,1)}\bigr).
    \end{align*}
    If $G\in C^{r-1}([0,1])$, then
    \[
      \norm{R_{\eps,p}}{C^r([0,1])}\lesssim |p|+\norm{G}{C^{r-1}([0,1])}.
    \]
    If $G\in C^1([0,1])$, then
    \[
      \norm{R_{\eps,p}-R_{0,p}}{C^1([0,1])}\lesssim\eps(|p|+\norm{G}{C^1([0,1])}).
    \]
  \end{lemma}
  \begin{proof}
    We set $J=(-1,1)$, and denote the extensions of $B,C,G$
    by $\widetilde B,\widetilde C,\widetilde G$. We extend $B,C$ in
    $C^{r-1}(\overline J)$, preserving a positive diagonal lower
    bound $b_{\rm ext}$ for $\widetilde B$.
    \revision{For coefficient families with bounded $C^{r-1}$ norms and a common
    positive lower bound $b_*$, these extensions can be chosen with uniformly
    bounded $C^{r-1}$ norms and $b_{\rm ext}\geq b_*/2$. Indeed, a bounded
    extension on a sufficiently short interval to the left of zero preserves
    this lower bound, by the uniform $C^1$ bound. A fixed smooth cutoff joins
    the extension to the constant endpoint values farther to the left.}
    We use a bounded extension operator for $G$, so that
    \begin{equation}\label{eq:regular-extension-norms}
     \norm{\widetilde G}{L^\infty(J)}
       \lesssim\norm{G}{L^\infty(0,1)},
     \qquad
     \norm{\widetilde G}{C^k(\overline J)}
       \lesssim\norm{G}{C^k([0,1])},\quad 1\leq k\leq r-1
    \end{equation}
    when the corresponding regularity is available.

    With $P=R_{\eps,p}'$, the equation on $J$ is
    \[
     \eps P'+\widetilde B P=\widetilde C R_{\eps,p}-\widetilde G.
    \]
    The diagonal variation-of-constants kernel for this equation is bounded componentwise by
    $\exp(-b_{\rm ext}(x-t)/\eps)$. Since $P(-1)=0$, this gives
    \[
     |P(x)|\lesssim \sup_{-1\le t\le x}|R_{\eps,p}(t)|
                         +\norm{\widetilde G}{L^\infty(J)}.
    \]
    Integrating $R_{\eps,p}'=P$ from $-1$ to $x$ and applying Gronwall's
    inequality to the running supremum of $|R_{\eps,p}|$ gives
    \[
     \norm{R_{\eps,p}}{L^\infty(J)}+\norm{P}{L^\infty(J)}
       \lesssim |p|+\norm{\widetilde G}{L^\infty(J)}
       \lesssim |p|+\norm{G}{L^\infty(0,1)}.
    \]

    Let us write $D=R_{\eps,p}-R_{0,p}$ and let $T(x,t)$ be the homogeneous
    evolution matrix of the extended reduced equation. Then
    $D'=\widetilde B^{-1}\widetilde C D-\eps\widetilde B^{-1}P'$
    and $D(-1)=0$. Integration by parts in the variation-of-constants
    formula gives
    \[
     D(x)=-\eps\bigl[T(x,t)\widetilde B(t)^{-1}P(t)\bigr]_{t=-1}^{t=x}
          +\eps\int_{-1}^x
            \partial_t\bigl(T(x,t)\widetilde B(t)^{-1}\bigr)P(t)\,\mathrm{d}t .
    \]
    The evolution matrix and the differentiated kernel are bounded for
    $-1\leq t\leq x\le1$. Thus
    \[
     \norm{D}{L^\infty(J)}
     \lesssim \eps\norm{P}{L^\infty(J)}
     \lesssim \eps\bigl(|p|+\norm{G}{L^\infty(0,1)}\bigr).
    \]
    By restricting these estimates to $(0,1)$, we get the two asserted bounds for bounded measurable $G$.

    If $G\in C^{r-1}([0,1])$, differentiating the equation for $P$ on
    $J$ gives, for $1\leq k\leq r-1$,
    \[
     \eps(P^{(k)})'+\widetilde B P^{(k)}
       =(\widetilde C R_{\eps,p}-\widetilde G)^{(k)}
           -\sum_{j=1}^k \binom{k}{j}\widetilde B^{(j)}P^{(k-j)}.
    \]
    The forcing uses derivatives of $P$ through order $k-1$
    and of $\widetilde B,\widetilde C,\widetilde G$ through order $k\leq r-1$.
    The equations first give
    \[
     \norm{P^{(k)}}{L^\infty(J)}
     \lesssim \eps^{-k}
            \bigl(|p|+\norm{\widetilde G}{C^{r-1}(\overline J)}\bigr).
    \]
    We apply a variation of constants successively on
    $I_k=(-1+k/r,1)$ for $k\in\{0,\ldots,r-1\}$. At step $k\geq 1$,
    we start the integration at the left endpoint of $I_{k-1}$. The
    forcing is uniformly bounded there by induction, and the initial
    polynomial bound is multiplied by $\exp(-b_{\rm ext}/(r\eps))$
    on $I_k$. Thus all derivatives of $P$ through order $r-1$ are
    uniformly bounded on $I_{r-1}$. By restriction to $[0,1]$ and using
    \eqref{eq:regular-extension-norms} we obtain
    \[
     \norm{R_{\eps,p}}{C^r([0,1])}
     \lesssim |p|+\norm{\widetilde G}{C^{r-1}(\overline J)}
     \lesssim |p|+\norm{G}{C^{r-1}([0,1])}.
    \]

    If $G\in C^1([0,1])$, we set
    $Q=\widetilde B^{-1}(\widetilde C R_{\eps,p}-\widetilde G)$
    on $J$. Then
    \[
     \norm{Q'}{L^\infty(J)}
     \lesssim |p|+\norm{\widetilde G}{C^1(\overline J)}
     \lesssim |p|+\norm{G}{C^1([0,1])}.
    \]
    The equation $\eps(P-Q)'+\widetilde B(P-Q)=-\eps Q'$ gives
    \[
     |P(x)-Q(x)|
       \lesssim \bigl(|p|+\norm{G}{C^1([0,1])}\bigr)
        \bigl(e^{-b_{\rm ext}(x+1)/\eps}+\eps\bigr),
     \qquad -1\leq x\leq 1.
    \]
    For $x\in[0,1]$, the exponential is $\lesssim\eps$.
    Using $D'=B^{-1}CD+(P-Q)$ on $[0,1]$ gives
    $\norm{D}{C^1([0,1])}\lesssim\eps\bigl(|p|+\norm{G}{C^1([0,1])}\bigr)$.
  \end{proof}

  \begin{lemma}\label{lem:conv-fast}
    Let $0<\kappa<b_+<b_*$ be fixed, with $B,C$ as in
    Lemma~\ref{lem:conv-regular}. We extend them to $[0,\infty)$
    with bounded derivatives through order $r-1$, keeping the diagonal
    entries of $B$ above $b_+$. Such an extension is obtained by
    extending just to the right of $1$ and using a cutoff to join to
    constant coefficients. We write
    $\norm{z}{\sigma}=\sup_{y\geq 0} \e^{\sigma y}|z(y)|$.
    For $a\in\R^m$ the half-line problem in the stretched coordinate
    $y=x/\eps$ is
    \begin{equation}\label{eq:profile}
       -w''(y)-B(\eps y)w'(y)=-\eps C(\eps y)w(y),\qquad
       w(0)=a,\quad
       w(\infty)=0 .
    \end{equation}
    For sufficiently small $\eps$, it has a unique solution with
    finite $\norm{w}{\kappa}$ and
    $\norm{w^{(j)}}{\kappa}\lesssim |a|$ for $0\leq j\leq r$. With
    $D_a(y)=(a_i \e^{-b_i(0)y})_{i=1}^m$, it also satisfies
    \begin{equation}\label{eq:freeze}
     \norm{(w-D_a)^{(j)}}{\kappa}\lesssim \eps |a|,\quad 0\leq j\leq r.
    \end{equation}
  \end{lemma}
  \begin{proof}
    Let us first consider $-v''-b_i(\eps y)v'=f$ with $v(0)=a_i$ and
    $v(\infty)=0$. We set $J_i(y)=\int_0^y b_i(\eps t)\,\dt$.
    Then it follows
    \[
       v'(y)=d \e^{-J_i(y)}-\int_0^y \e^{-(J_i(y)-J_i(t))}f(t)\dt.
    \]
    The condition $\int_0^\infty v'=-a_i$ determines $d$ uniquely,
    since $\int_0^\infty e^{-J_i}\geq 1/\norm{b_i}{\infty}$.
    The convolution is bounded in the weighted norm by
    $\norm{f}{\sigma}/(b_+-\sigma)$. Integrating $v'$ back from infinity
    gives, for any $0<\sigma<b_+$,
    \begin{equation}\label{eq:conv-scalar-fast}
       \norm{v}{\sigma}+\norm{v'}{\sigma}
         \lesssim |a_i|+\norm{f}{\sigma}.
    \end{equation}
    When $v'(0)=d$ is prescribed, the same representation and integration
    from infinity give \eqref{eq:conv-scalar-fast} with $|d|$ in place
    of $|a_i|$. We apply the value version componentwise with
    $f=-\eps C(\eps y)w$. For sufficiently small $\eps$ this gives
    a contraction in $\norm{\cdot}{\kappa}$ and in $\norm{\cdot}{\sigma}$
    for a fixed $\kappa<\sigma<b_+$. The solution in the latter space
    is also in the former, so the two solutions coincide. Differentiation
    of the equation gives $\norm{w^{(j)}}{\sigma}\lesssim |a|$ for
    $0\leq j\leq r$.
    This requires at most $r-2$ differentiations of the
    second-order equation.

    To compare $w$ with $D_a$, we apply the scalar value estimate at rate
    $\kappa$ to their difference, whose forcing is
    $-\eps C(\eps y)w+(B(\eps y)-B(0))D_a'$ and whose value at $0$
    vanishes. The coefficient difference satisfies
    $\norm{B(\eps y)-B(0)}{}\lesssim\eps y$.
    To estimate derivatives through order $r$, we differentiate
    the difference equation at most $r-2$ times. For $k\geq 1$ the
    $k$th $y$-derivative of $B(\eps y)-B(0)$ is bounded by
    $\eps^k\norm{B^{(k)}}{L^\infty}$, where $B$ denotes the extended
    coefficient. Together with the undifferentiated bound above and
    $y\e^{-b_*y}\lesssim\e^{-\kappa y}$, this gives the $\ord{\eps}$
    forcing bounds at rate $\kappa$.
    This gives \eqref{eq:freeze}. The argument holds at each fixed rate
    below $b_+$, provided $\eps$ is sufficiently small for that rate.
  \end{proof}

  \subsection{Transmission conditions and uniform decomposition}
  \begin{theorem}\label{thm:decomp}
    Let $m,h$ be fixed and $r\geq 2$ be an integer. We assume that $B,C$ are
    $C^{r-1}$ on the closed folded interval, that $B$ is diagonal with
    $b_*:=\min_{i,x}b_i(x)>0$, and that the spectral condition
    \eqref{eq:redmat} holds. Let $G\in L^\infty(0,1;\R^m)$ and
    $g_L,g_R\in\R$. We use the shorthand $M_\infty=\norm{G}{L^\infty}+|g_L|+|g_R|$,
    and, when $G\in C^k([0,1];\R^m)$,
    $M_k=\norm{G}{C^k}+|g_L|+|g_R|$ for integers $k\geq 1$.

    For every $0<\kappa<b_*$ there is an $\eps_0>0$ such that for
    $0<\eps\leq\eps_0$ the folded problem has a unique
    solution in $W^{2,\infty}$. It can be written as $V=R_\eps+E_\eps$,
    where $L_\eps R_\eps=G$ and $L_\eps E_\eps=0$. With $R_0$ as the
    reduced solution, we have
    \begin{align}
     \norm{R_\eps}{W^{1,\infty}}&\lesssim M_\infty,&
     \norm{R_\eps-R_0}{L^\infty}&\lesssim M_\infty\eps,\label{eq:smooth-bound}\\
     |E_{\eps,1}^{(j)}(x)|&\lesssim M_\infty\eps^{-j}\e^{-\kappa x/\eps},&
     |E_{\eps,i}^{(j)}(x)|&\lesssim M_\infty\eps^{1-j}\e^{-\kappa x/\eps},
           \quad 2\leq i\leq m,\label{eq:layer-bound}
    \end{align}
    for $0\leq j\leq r$. The regular part also satisfies
    \begin{align}
     \norm{R_\eps}{C^r}&\lesssim M_{r-1}     &&\text{if }G\in C^{r-1},\label{eq:regular-high}\\
     \norm{R_\eps-R_0}{C^1}&\lesssim M_1\eps &&\text{if }G\in C^1.\label{eq:regular-c1}
    \end{align}
    The implicit constants and $\eps_0$ can be chosen uniformly for fixed
    $m,h,r,\kappa$ over families with bounded $C^{r-1}$ norms of $B,C$,
    a common lower bound $b_*>\kappa$, and a common bound
    $\sigma_{\min}(I-K_{\rm tr})\geq\delta>0$.
    They are independent of $\eps$ and of the data $G,g_L,g_R$. In physical
    coordinates the layers lie to the right of their associated nodes and
    have scale $h\eps$.
  \end{theorem}
  \begin{proof}
    Take the regular solution $R_\eps$ and fast solution $w$ from Lemmas~\ref{lem:conv-regular}
    and~\ref{lem:conv-fast}. Set $E_\eps(x)=w(x/\eps)$ and impose
    \eqref{eq:trans} on $R_{\eps,p}+E_\eps$.
    By \eqref{eq:freeze}, $w'(0)=-B(0)a+\ord{\eps}|a|$, and $w$ and its
    $y$-derivatives at $1/\eps$ are exponentially small.
    In each derivative condition multiply by $\eps$. This yields a square
    affine system for $(p,a)$, of size $2m$. Its matrices converge with
    error $\ord{\eps}$ to the limiting system
    \begin{align*}
     R_{0,p,1}(0)+a_1&=g_L,& R_{0,p,m}(1)&=g_R,\\
     R_{0,p,i}(0)+a_i-R_{0,p,i-1}(1)&=0,&
     -b_i(0)a_i&=0 \qquad(2\le i\le m).
    \end{align*}
    The right-hand sides after moving the particular solutions to the data
    converge with error $\ord{\eps}M_\infty$: the value rows use the
    $L^\infty$ comparison and the derivative rows use the uniform
    bound on $R_{\eps,p}^\prime$ together with their factor $\eps$.
    The limiting derivative rows give $a_i=0$ for $i\geq 2$. The remaining
    rows determine $R_0$ by the matching argument of
    Theorem~\ref{thm:reduced-solvability}, which also applies to
    $G\in L^\infty$ using the integral form of the reduced equation,
    and then $a_1$ in the limit equals $A:=g_L-R_{0,1}(0)$. The norm of the inverse limiting
    matching matrix is bounded in terms of $(I-K_{\rm tr})^{-1}$,
    $b_*^{-1}$ and the reduced evolution and its inverse. The latter
    are bounded by Gronwall's inequality in terms of $\norm{B^{-1}C}{\infty}$.
    Thus the system is invertible for sufficiently
    small $\eps$, $|p|+|a|\lesssim M_\infty$, and $(p,a)$ differs from its limit
    by $\ord{\eps}M_\infty$. In particular $a_i=\ord{\eps}M_\infty$ for $i\geq 2$.
    The invertible matching matrix for homogeneous data also gives $2m$
    linearly independent homogeneous solutions from the regular and fast
    families, because any linear dependence would have zero matching data.
    These span the $2m$-dimensional homogeneous solution space, which proves
    uniqueness. The estimates for the regular initial-value problem
    and the $\ord{\eps}M_\infty$ change in $p$ give \eqref{eq:smooth-bound},
    \eqref{eq:regular-high}, and \eqref{eq:regular-c1} under their
    respective data assumptions. In the comparison with $R_0$ the
    change in $p$ contributes a homogeneous reduced solution.
    The bounds on $a$ and \eqref{eq:freeze} give \eqref{eq:layer-bound}.
  \end{proof}

  We next extend the decomposition to $0<\eps\leq 1$.
  We denote by $Y_{\eps,c}$ the homogeneous solution of
  $L_\eps Y_{\eps,c}=0$ with $(Y_{\eps,c}(0),Y_{\eps,c}'(0))=c\in\R^{2m}$.
  For $Y\in C^1([0,1];\R^m)$ we define its boundary and transmission residual
  by
  \[
   \mathcal B Y= \begin{pmatrix}[c]
                  Y_1(0)\\
                  Y_m(1)\\
                  (Y_i(0)-Y_{i-1}(1))_{i=2}^m\\
                  (Y_i'(0)-Y_{i-1}'(1))_{i=2}^m
                 \end{pmatrix},
   \qquad
   D_\eps c:=\mathcal B Y_{\eps,c}.
  \]
  Thus $D_\eps\in\R^{2m\times 2m}$ is the full transmission matrix in
  initial-value coordinates.

  \begin{theorem}[Uniform decomposition for $0<\eps\leq 1$]\label{thm:full-parameter}
    We assume the hypotheses of Theorem~\ref{thm:decomp}, fix
    $0<\kappa<b_*$, and let $\eps_0\in(0,1]$ be a threshold from that
    theorem. The full transmission problem is uniquely solvable for
    arbitrary data at every $0<\eps\leq 1$ if and only if $D_\eps$ is
    invertible for every $\eps\in[\eps_0,1]$. Under this condition there is
    an exact decomposition $V=R_\eps+E_\eps$ with $L_\eps R_\eps=G$ and
    $L_\eps E_\eps=0$. Estimates \eqref{eq:smooth-bound} and
    \eqref{eq:layer-bound}, and the additional bounds
    \eqref{eq:regular-high} and \eqref{eq:regular-c1} under their
    respective data assumptions, hold throughout $0<\eps\leq 1$
    with constants independent of $\eps$ and of the data.

    For coefficient families satisfying the uniform hypotheses of
    Theorem~\ref{thm:decomp}, we can take a common threshold $\eps_0$.
    Then the decomposition bounds are uniform over the family if, in addition,
    \[
       \sigma_{\min}(D_\eps)\geq\delta_1>0,\qquad \eps_0\leq\eps\leq 1,
    \]
    with a common $\delta_1$.
  \end{theorem}
  \begin{proof}
    For fixed positive $\eps$, let $Z_\eps$ solve $L_\eps Z_\eps=G$ with
    $Z_\eps(0)=Z_\eps'(0)=0$. Every solution of the differential equation
    has the form $V=Z_\eps+Y_{\eps,c}$. Its boundary and transmission
    conditions are equivalent to
    \[
       D_\eps c=(g_L,g_R,0,\ldots,0)^\top-\mathcal B Z_\eps.
    \]
    An invertible $D_\eps$ gives a unique solution for arbitrary data.
    A singular $D_\eps$ gives a nonzero homogeneous transmission solution,
    by uniqueness of the initial-value problem. Together with
    Theorem~\ref{thm:decomp} on $(0,\eps_0]$, this proves the equivalence.

    On $[\eps_0,1]$ the fundamental matrix of the first-order system for
    $(V,V')$ is continuous in $\eps$. Hence for fixed coefficients
    invertibility on this compact interval gives a uniform bound on
    $\norm{D_\eps^{-1}}{2}$. For a coefficient family this bound follows from
    the assumed singular-value estimate. Since $\eps^{-1}\leq\eps_0^{-1}$,
    Gronwall's inequality for the first-order system yields
    \[
     \norm{Z_\eps}{C^1}\lesssim\norm{G}{L^\infty},\qquad
     \norm{Y_{\eps,c}}{C^1}\lesssim|c|,
    \]
    with implicit constants depending on $\eps_0$ and the coefficient
    bounds. The matching equation then gives $|c|\lesssim M_\infty$, hence we have
    $\norm{V}{W^{1,\infty}}\lesssim M_\infty$. When $G\in C^{r-1}$,
    differentiating $V''=\eps^{-1}(-BV'+CV-G)$ successively gives
    $\norm{V}{C^r}\lesssim M_{r-1}$ with the same uniformity.

    We use the decomposition of Theorem~\ref{thm:decomp} for
    $0<\eps\leq\eps_0$. For $\eps>\eps_0$ set $R_\eps=V$ and $E_\eps=0$.
    The reduced integral equation and its matching system yield
    $\norm{R_0}{W^{1,\infty}}\lesssim M_\infty$. Hence on the latter
    interval we have $\norm{R_\eps-R_0}{L^\infty}\lesssim(\eps/\eps_0)M_\infty$.
    For $G\in C^1$ the same argument gives the $C^1$ difference bound
    with $M_1$. The fast estimates hold because $E_\eps=0$.
  \end{proof}

  \begin{remark}
    Let us assume that $b_i(0)=b_{i-1}(1)$ for $2\leq i\leq m$ and that
    $C_s+B'/2\ge-\mu I$ pointwise for some
    $0\leq\mu<\eps_0\pi^2/m^2$. Then $D_\eps$ is invertible throughout
    $[\eps_0,1]$. Indeed, for a homogeneous transmission solution $V$,
    integration by parts gives
    \[
       0=\eps\norm{V'}{L^2}^2+\int_0^1 V^\top(C_s+B'/2)V\,\dx
         \geq \eps\norm{V'}{L^2}^2-\mu\norm{V}{L^2}^2.
    \]
    The diffusion boundary terms cancel by value and derivative matching,
    the convection terms cancel by value matching and the condition on
    the $b_i$, and the physical endpoint terms vanish. Joining the
    components on the interval $(0,m)$ gives an $H^1_0(0,m)$ function,
    so $\norm{V'}{L^2}^2\geq (\pi/m)^2\norm{V}{L^2}^2$. This forces $V=0$
    for every $\eps\in[\eps_0,1]$.
  \end{remark}

  \subsection{Leading interior layer profiles}

  \begin{remark}\label{rem:conv-leading-profiles}
    We assume the hypotheses of Theorem~\ref{thm:decomp} with $G\in C^1$
    and use the decomposition from its proof. Set $A=g_L-R_{0,1}(0)$ and, for
    $2\leq i\leq m$, set $d_i=C_{i1}(0)$ and
    $\Delta_i=R_{0,i}'(0)-R_{0,i-1}'(1)$. For sufficiently small $\eps$,
    the leading profile on cell $i$ is $\eps W_i(x/\eps)$, where $W_i$ satisfies
    \[
       W_i''+b_i(0)W_i'=d_i A \e^{-b_1(0)y},\qquad
       W_i'(0)=-\Delta_i,\qquad
       W_i(\infty)=0.
    \]
    More precisely, for $0\leq j\leq r$ we have
    \[
       \left|\frac{d^j}{dx^j}\bigl(E_{\eps,i}(x)-\eps W_i(x/\eps)\bigr)\right|
       \lesssim M_1\eps^{2-j}\e^{-\kappa x/\eps},\qquad x\in[0,1].
    \]
    Indeed, \eqref{eq:freeze} and the matching estimates give
    $w(y)=A\e^{-b_1(0)y}e_1+\ord{\eps}M_\infty$ in the weighted norm at
    any fixed intermediate rate $\kappa<\sigma<b_+$. This holds also for
    derivatives through order $r$. Derivative matching and
    \eqref{eq:regular-c1} give $w_i'(0)=-\eps\Delta_i+\ord{\eps^2}M_1$.
    Subtracting the two profile equations for $w_i$ and $\eps W_i$
    leaves a forcing of order $\eps^2 M_1$ in the $\kappa$-weighted
    norm, including its derivatives through order $r-2$. In particular,
    the factor $\eps y$ from varying coefficients is absorbed by the
    faster decay at rate $\sigma$. The scalar estimate
    \eqref{eq:conv-scalar-fast} with prescribed derivative, followed
    by differentiation of the equation, yields the stated bound.

    {
    The profile equation and its conditions give the equivalence
    \[
      W_i\equiv0\quad\Longleftrightarrow\quad d_i A=0\quad\text{and}\quad\Delta_i=0.
    \]
    Thus both the contribution from the outflow layer and the derivative mismatch
    must vanish at leading order for the corresponding layer to be at most
    of order $\eps^2$.
    }

    If $b,a_k,f$ are smooth across the physical interfaces and the
    sampled exterior data are continuous up to the physical endpoints,
    the reduced value matching cancels all shifted trace differences
    except the one crossing $s=0$, where the difference is $-A$.
    Consequently
    \[
       \Delta_i=-\frac{d_i A}{b_i(0)},\qquad d_i=a_{1-i}((i-1)h).
    \]
    Thus a direct negative shift $k=1-i$ couples the outflow cell 1
    with cell $i$ and $d_i A\ne0$ produces
    a nonzero leading profile to the right of $(i-1)h$. If $d_i A=0$,
    the layer there is at most $\ord{\eps^2}$ under these smoothness
    assumptions. For general piecewise smooth folded data, the
    derivative jump alone can produce an $\ord{\eps}$ layer. For one
    negative shift and a common constant convection coefficient,
    $W_2$ is an exponential times a polynomial of degree at most one, as in
    \cite[Theorem~2.2]{BFLRconv23}.
  \end{remark}

\section{Numerical analysis}\label{sec:analysis}
\subsection{Common layer-adapted meshes}\label{sec:conv-meshes}
  We use the same mesh for all components of the folded solution.
  The first component can have a strong layer at $x=0$, whereas the
  interior layers in the other components are weaker. Coarser meshes
  can be used for those components, as in \cite[Section~3.3]{BFLRconv23}.

  Let $\mathcal T=\{[x_{j-1},x_j]:1\le j\le n\}$ be the common partition of $[0,1]$.
  In physical coordinates the nodes are $s_i(x_j)$ on cell $I_i$.
  Each shift within the domain maps an element to the element with
  the same local index in the target cell. We denote the prescribed
  number of elements before subdivision by $N$ and the actual number
  per cell by $n$.
  The decomposition places all layers at the left endpoint in the
  folded coordinate, so one-sided grading resolves the outflow layer
  and the weak interior layers simultaneously. The same repetition
  of a one-sided partition is used on two cells in
  \cite[Section~2]{BFRDuran24} and \cite[Section 3.2]{BFLRconv23}.

  The common partition and the use of the maximum elementwise monitor
  integral as a mesh-resolution parameter follow \cite[Section~3.1]{FranzGPT27a}.
  In the reaction--diffusion problem the monitor resolves layers at both endpoints
  of the reference interval.
  Here all layer profiles decay from $x=0$, so we use a one-sided monitor.

  For the use of equidistribution and mesh characterising functions
  in fitted-mesh analysis, see \cite[Chapter~2]{LinssMeshes10}.
  The $S$-type construction follows \cite{RL99,RST08}.
  We fix the polynomial degree $p\geq 1$ and a decay rate $\kappa$ from
  Theorem~\ref{thm:decomp}. Let $0<\alpha<\kappa/(p+1)$, and set
  \begin{equation}\label{eq:conv-monitor}
     b_L(x)=e^{-\alpha x/\eps},\qquad
     H=\max_{[a,b]\in\mathcal T}(b-a),\qquad
     \Theta=\max_{[a,b]\in\mathcal T}\int_a^b
                    \bigl(1+\eps^{-1}b_L(x)\bigr)\,\dx .
  \end{equation}
  The integral on an element is
  $b-a+\alpha^{-1}(b_L(a)-b_L(b))$.
  In particular, $H\leq\Theta\leq 1+\alpha^{-1}$.

  \paragraph{S-type meshes.}
    For even $N\geq 4$, we set
    \[
       \tau=\min\{1/2,(\eps/\alpha)\ln N\},\qquad
       \zeta=b_L(\tau).
    \]
    Let $\psi\colon[0,1/2]\to[\zeta,1]$ be strictly decreasing and
    Lipschitz with $\psi(0)=1$ and $\psi(1/2)=\zeta$. We set
    $x_j=-(\eps/\alpha)\ln\psi(j/N)$ for $0\leq j\leq N/2$
    and use $N/2$ uniform intervals on $[\tau,1]$. Examples are the
    \emph{Shishkin mesh}, $\psi(t)=\zeta^{2t}$, and the
    \emph{Bakhvalov--Shishkin mesh}, $\psi(t)=1-2(1-\zeta)t$.
    If necessary, we subdivide intervals into equal pieces of length
    at most $2/N$. The number of intervals after subdivision is
    between $N$ and $N+N/2$, and the monitor integral of a subinterval
    is bounded by that of its parent. The Shishkin mesh already
    satisfies this step bound. When $\tau=1/2$ the Shishkin mesh
    is uniform and the other generators may still grade the first half.

  \paragraph{Equidistributed Bakhvalov mesh.}
    Following the Bakhvalov construction \cite{Bakhvalov69}, we define
    $N$ intervals by equidistributing
    \[
     w_\eps(x)=\max\{1,\eps^{-1}b_L(x)\},\qquad
     \int_0^{x_j}w_\eps(x)\,\dx
        =\frac{j}{N}\int_0^1 w_\eps(x)\,\dx,
     \quad 0\leq j\leq N.
    \]

  \paragraph{Dur\'an-type mesh.}
    We use the initial uniform steps and subsequent geometric grading of
    \cite[Section~2]{DuranLombardi06}, adapted to
    the repeated one-sided partition as in \cite[Section~2]{BFRDuran24}.
    For $0<\delta\le1/2$, we start from $x_0=0$ and set
    \[
     x_{j+1}=\min\{1,x_j+\delta\max(\eps,x_j)\}
    \]
    until reaching $1$. The initial steps have length $\delta\eps$,
    subsequent full steps increase geometrically, and the last
    step is clipped at $1$.

\subsection{Galerkin approximation in the energy norm}\label{sec:conv-energy}
  Let $X_0$ consist of all $U\in H^1(0,1;\R^m)$ satisfying
  \eqref{eq:bc} with $g_L=g_R=0$ for some $t\in\R^{m-1}$.
  We write $X_g$ for the affine space with the same interface conditions
  and physical endpoint values $g_L,g_R$. Let
  \[
   \norm{W}{\eps}^2=\eps\norm{W'}{L^2}^2+\norm{W}{L^2}^2,\qquad
     a_\eps(W,Z)=(\eps W',Z')-(BW',Z)+(CW,Z),
  \]
  where all inner products are in $L^2(0,1;\R^m)$.
  The weak formulation is $a_\eps(V,Z)=(G,Z)$ for $Z\in X_0$,
  with $V\in X_g$. The diffusion boundary terms cancel at the
  interfaces by derivative matching. For degree $p$, let
  $X_{g,\mathcal T}$ and $X_{0,\mathcal T}$ be the intersections of
  $X_g$ and $X_0$ with the componentwise continuous piecewise
  polynomials of degree at most $p$ on $\mathcal T$.
  The Galerkin solution $V_{\mathcal T}\in X_{g,\mathcal T}$ satisfies
  $a_\eps(V_{\mathcal T},Z)=(G,Z)$ for every $Z\in X_{0,\mathcal T}$.
  All integrals in the method are computed exactly.

  We assume $b_i(0)=b_{i-1}(1)$ for $2\leq i\leq m$ and the coercivity assumption
  \begin{equation}\label{eq:conv-fem-coercive}
     C_s+\tfrac12 B'\geq\gamma I,\qquad \gamma>0.
  \end{equation}
  For $Z\in X_0$, the convection boundary terms cancel by the value
  constraints and the matching of $b_i$. Hence
  \[
     a_\eps(Z,Z)
       =\eps\|Z'\|_{L^2}^2+
         ((C_s+\tfrac12 B')Z,Z)\geq\min(1,\gamma)\norm{Z}{\eps}^2 .
  \]
  Let $\ell(s)=g_L+(g_R-g_L)s/(mh)$ and $L=(\ell\circ s_i)_{i=1}^m$.
  For every $p\geq1$ we have $X_{g,\mathcal T}=L+X_{0,\mathcal T}$.
  Subtracting $L$ gives the lifted right-hand side
  $\widetilde G=G+BL'-CL$. We retain the original data in the estimates.
  Coercivity therefore gives a unique Galerkin solution. It also
  gives unique solvability of the reduced and full continuous problems,
  as in Remark~\ref{rem:reduced-checks} and
  Theorem~\ref{thm:full-parameter}.

  For coefficient families with bounded $C^p$ norms and common margins
  $b_*,\gamma$, the transmission matrices have uniform singular-value
  bounds. Indeed, the family is precompact in $C^0$, since $p\geq 1$.
  For every $Z\in X_0$, the inequality
  $-(BZ',Z)+(CZ,Z)\geq\gamma\norm{Z}{L^2}^2$
  passes to the $C^0$ closure by uniform convergence of the
  coefficients. The matching of the $b_i$ and their positive lower
  bound also pass to the closure. The same integration by parts on
  the space with only the homogeneous right endpoint and interface
  conditions adds the nonnegative term $b_1(0)|Z_1(0)|^2/2$.
  The resulting inequality passes to the closure on that space and
  gives reduced uniqueness there. The inequality on $X_0$
  gives full uniqueness on the closure for every $\eps>0$.
  Continuous dependence of the transmission matrices on the
  coefficients then gives the uniform bound for the reduced matrix
  and, after choosing a common $\eps_0$, for the full matrices on
  $[\eps_0,1]$.

  The energy argument uses the regular--layer splitting and Galerkin
  orthogonality familiar from scalar fitted-mesh analyses, including
  the Shishkin result of \cite{StynesORiordan97},
  the Bakhvalov--Shishkin analysis of \cite{LinssBS00}, and
  the Bakhvalov-type analysis of \cite{RoosBakhvalov06}.
  In the one-shift problem, the authors of
  \cite[Theorem~3.2]{BFRDuran24} likewise integrate the outflow
  layer contribution to the convection error by parts. Here we
  construct a comparison function with exact component endpoint
  values and control its layer error by a common monitor estimate.

  Let $I$ be the componentwise degree-$p$ Lagrange interpolation operator with a fixed
  reference node set including both endpoints. On an element $K$ of
  length $h_K$, scaling the one-dimensional interpolation estimate
  gives, for $j=0,1$,
  \[
   \norm{(z-Iz)^{(j)}}{L^2(K)}
     \lesssim h_K^{p+1-j}\norm{z^{(p+1)}}{L^2(K)} .
  \]
  For the layer part we construct an endpoint-preserving comparison
  function whose $L^2$ error can be used in the convection term after
  integration by parts.
  \begin{lemma}[Layer approximation]\label{lem:conv-layer-approx}
    Let $0<\eps\leq 1$. We suppose $E\in C^{p+1}([0,1];\R^m)$ satisfies
    $|E^{(j)}(x)|\lesssim M_E\eps^{-j}e^{-\kappa x/\eps}$
    for $0\leq j\leq p+1$. We choose $0<\alpha<\kappa/(p+1)$ in
    \eqref{eq:conv-monitor} and assume $\Theta\leq\Theta_*$, where
    $\Theta_*:=\e^{-\alpha}(1-\e^{-\alpha})/(2\alpha)$.
    There is a componentwise continuous piecewise polynomial $JE$ of
    degree at most $p$, agreeing with $E$ at both endpoints, such that
    $e_E=E-JE$ satisfies
    \begin{equation}\label{eq:conv-layer-approx}
       \norm{e_E}{\eps}\lesssim M_E\Theta^p,\qquad
       \eps^{-1/2}\norm{e_E}{L^2}\lesssim M_E\Theta^{p+1}.
    \end{equation}
  \end{lemma}

  \begin{proof}
    On every element $K=[a,b]$ of length $h_K\leq\eps$ we have
    \[
     (h_K/\eps)b_L(a)
       \leq \e^\alpha\int_K
             \eps^{-1}b_L(x)\,\dx
       \lesssim\Theta.
    \]
    If all elements satisfy $h_K\leq\eps$, we set $J E=I E$.

    Otherwise, let $\lambda$ be the left endpoint of the first element
    of length greater than $\eps$. Its monitor integral gives
    $b_L(\lambda)\lesssim\Theta$.
    More precisely, the contribution
    from the exponential monitor on this element is at least
    $b_L(\lambda)(1-\e^{-\alpha})/\alpha$. If $\lambda<\eps$ this
    exceeds $\Theta_*$, contradicting the hypothesis.

    When there is a long element we have $\lambda\geq\eps$ and choose a smooth cutoff
    $\chi$ equal to $1$ for $x\leq\lambda-\eps$ and to $0$ for
    $x\geq\lambda$, with $|\chi^{(k)}(x)|\lesssim\eps^{-k}$. We set
    \[
       JE=I(\chi E)+x E(1).
    \]
    This approximation has the required endpoint values. The
    interpolation term is supported on elements to the left of
    $\lambda$, all of length at most $\eps$. On these elements,
    $|(\chi E)^{(p+1)}(x)|\lesssim M_E\eps^{-(p+1)}\e^{-\kappa x/\eps}$
    by the layer bounds and
    the cutoff derivative bounds. The same derivative estimate holds
    with $\chi=1$ when all elements are short. Using on $K=[a_K,b_K]$ the estimate
    $h_K/\eps\lesssim\Theta \e^{\alpha a_K/\eps}$ and $x\geq a_K$, we obtain
    for $j\in\{0,1\}$
    \[
     \norm{((1-I)(\chi E))^{(j)}}{L^2}^2
       \lesssim M_E^2\eps^{-2j}\Theta^{2(p+1-j)}
                \int_0^1 \e^{-2(\kappa-(p+1-j)\alpha)x/\eps}\,\dx
       \lesssim M_E^2\eps^{1-2j}\Theta^{2(p+1-j)}.
    \]
    Integrating on $[\lambda-\eps,1]$ gives
    \[
       \eps^{-1/2}\norm{(1-\chi)E}{L^2}+\eps^{1/2}\norm{((1-\chi)E)'}{L^2}
         \lesssim M_E \e^{-\kappa\lambda/\eps}.
    \]
    For $\revision{xE(1)}$ the same weighted norm is
    \[
       \eps^{-1/2}\norm{\revision{xE(1)}}{L^2}+\eps^{1/2}\norm{\revision{(xE(1))'}}{L^2}
         \lesssim M_E \eps^{-1/2}\e^{-\kappa/\eps}.
    \]
    Using $\lambda\leq 1$ and $\kappa-(p+1)\alpha>0$, both are bounded by $M_E b_L(\lambda)^{p+1}$.
    The triangle inequality then gives \eqref{eq:conv-layer-approx},
    since $b_L(\lambda)\lesssim\Theta$.
  \end{proof}

  \begin{theorem}[Energy-norm convergence]\label{thm:conv-energy}
    Fix an integer $p\geq 1$. We assume $B$ is diagonal with entries
    bounded below by $b_*>0$, $B,C\in C^p([0,1])$, and the preceding convection
    matching and coercivity conditions hold. Let $G\in C^p([0,1];\R^m)$.
    We use the decomposition estimates with $r=p+1$.
    For $0<\eps\leq 1$ and any common partition $\mathcal T$, the Galerkin
    solution satisfies
    \begin{equation}\label{eq:conv-energy}
       \norm{V-V_{\mathcal T}}{\eps}
         \lesssim \bigl(M_p H^p+M_\infty\Theta^p\bigr).
    \end{equation}
    The implicit constant may depend on $p,m,\alpha,\kappa$, the coefficient bounds, and
    the positive convection and coercivity margins.
  \end{theorem}
  \begin{proof}
    If $\Theta>\Theta_*$, we subtract the folded affine lift $L$ from both solutions. For $Z\in X_0$ the right-hand side
    after lifting satisfies
    \[
      |(G,Z)-a_\eps(L,Z)|
      \lesssim M_\infty\bigl(\sqrt{\eps}\norm{Z'}{L^2}+\norm{Z}{L^2}\bigr)
      \lesssim M_\infty\norm{Z}{\eps},
    \]
    since $\norm{L}{W^{1,\infty}}\lesssim |g_L|+|g_R|$ and $\eps\leq 1$.
    Coercivity and the bound on $L$ give
    $\norm{V}{\eps}+\norm{V_{\mathcal T}}{\eps}\lesssim M_\infty$, which proves
    \eqref{eq:conv-energy} in this case.

    For $\Theta\le\Theta_*$, the interpolation bound and
    \eqref{eq:regular-high} give, with $e_R=R_\eps-I R_\eps$,
    \[
     \norm{e_R}{\eps}+\norm{e_R'}{L^2}\lesssim M_p H^p.
    \]
    We apply Lemma~\ref{lem:conv-layer-approx} to $E_\eps$ with
    $M_E=M_\infty$, using \eqref{eq:layer-bound} and $\eps\leq 1$,
    and write $e_E=E_\eps-JE_\eps$.
    The comparison function $W=I R_\eps+JE_\eps$ belongs to
    $X_{g,\mathcal T}$ because its component endpoint values agree
    with those of $V$. We put $\xi=W-V_{\mathcal T}$. By Galerkin
    orthogonality we have $a_\eps(\xi,\xi)=-a_\eps(e_R+e_E,\xi)$.
    We bound the regular convection term directly by
    $\norm{e_R'}{L^2}\norm{B}{L^\infty}\norm{\xi}{L^2}$ and integrate
    the layer convection term by parts componentwise. The endpoint terms
    vanish because $e_E(0)=e_E(1)=0$, and
    \[
     |(B e_E',\xi)|
       \leq \norm{e_E}{L^2}\bigl(\norm{B}{L^\infty}\norm{\xi'}{L^2}
                                  +\norm{B'}{L^\infty}\norm{\xi}{L^2}\bigr)
       \lesssim\eps^{-1/2}\norm{e_E}{L^2}\norm{\xi}{\eps}.
    \]
    The diffusion and reaction terms are bounded in the energy norm.
    Coercivity, the estimates on $e_R,e_E$, and the triangle inequality
    prove \eqref{eq:conv-energy}.
  \end{proof}

  If $u_{\mathcal T}$ denotes the joined physical approximation, then we have
  \[
    \eps_{\mathrm{phys}}\norm{(u-u_{\mathcal T})'}{L^2(0,mh)}^2+
    \norm{u-u_{\mathcal T}}{L^2(0,mh)}^2=h\norm{V-V_{\mathcal T}}{\eps}^2,
  \]
  and the convergence result for the original problem follows.

  \begin{remark}
    Table~\ref{tab:mesh-bounds} summarises the energy estimates obtained
    from \eqref{eq:conv-energy} for the meshes of Section~\ref{sec:conv-meshes}. Here $N$ is the S-type count before
    subdivision, or the prescribed equidistributed count.
    \begin{table}[tbp]
      \centering
      \begin{tabular}{lc}
       Mesh&$\norm{V-V_{\mathcal T}}{\eps}$\\
       \hline
       General S-type mesh            &$\ord{N^{-p}(1+\|\psi'\|_\infty)^p}$\\
       Shishkin mesh                  &$\ord{(N^{-1}\ln N)^p}$\\
       Bakhvalov--Shishkin mesh       &$\ord{N^{-p}}$\\
       Equidistributed Bakhvalov mesh &$\ord{N^{-p}}$\\
       Dur\'an-type                   &$\ord{\delta^p}$
      \end{tabular}
      \caption{Energy-norm bounds in \eqref{eq:conv-energy} for several meshes\label{tab:mesh-bounds}}
    \end{table}
    On the fine part of an $S$-type mesh, each decrement of $b_L$
    is at most $\norm{\psi'}{L^\infty}/N$. On the uniform part it
    is at most $1/N$ when $b_L(\tau)=1/N$. When $\tau=1/2$,
    $|b_L'|\leq(\alpha/\eps)e^{-\alpha/(2\eps)}\lesssim 1$ there,
    giving the same order. Subdivision gives $H\leq 2/N$ and
    can only decrease the monitor integral. The Shishkin and
    Bakhvalov--Shishkin generators satisfy
    $\norm{\psi'}{L^\infty}\leq 2\ln N$ and
    $\norm{\psi'}{L^\infty}\leq 2$, respectively.
    Equidistribution gives $\Theta\lesssim N^{-1}$ for the Bakhvalov mesh
    because $1+\eps^{-1}b_L\leq 2w_\eps$ and
    $\int_0^1 w_\eps\leq 1+\alpha^{-1}$.

    On a Dur\'an-type step $[a,b]$ we have
    $b-a\leq\delta\max(\eps,a)\leq\delta$. Also
    \[
      b_L(a)-b_L(b)
      \leq \alpha\delta\max(1,a/\eps)e^{-\alpha a/\eps}
      \lesssim\delta.
    \]
    Thus $\Theta\lesssim\delta$. On a full step, $1+x_j/\eps$
    grows by a factor between $1+\delta/2$ and $1+\delta$.
    The last step grows by a factor at most $1+\delta$.
    Comparing the product of these factors with $1+\eps^{-1}$ gives
    $n\asymp\delta^{-1}\ln(1+\eps^{-1})$. Hence in terms of the element
    count, the energy error is bounded by
    $M_p[n^{-1}\ln(1+\eps^{-1})]^p$ up to a constant.
  \end{remark}

  {
  \begin{remark}
    The componentwise layer estimates suggest that coarser meshes could be
    used in cells containing only weak interior layers, particularly when
    the leading profiles vanish. For a single negative shift, such meshes
    have been analysed in \cite{BFLRconv23,BFRDuran24}. The use of
    component-dependent meshes for several shifts of either sign and the
    corresponding robust error analysis remain subjects for future work.
  \end{remark}
  }

\section{Numerical experiments}\label{sec:numerics}
\subsection{Test problems and layer structure}
  We consider two problems on $(0,3)$, each split into three unit cells.
  Since $h=1$, the physical and folded diffusion parameters coincide.
  We use continuous piecewise polynomials of degrees $p\in\{1,2,3\}$
  on Bakhvalov--Shishkin and equidistributed Bakhvalov meshes, with
  $\alpha=1/(4(p+1))$. This is admissible with $\kappa=1/2$ in both problems. We solve the Galerkin systems directly and use
  Gauss quadrature with degree of exactness at least $\max(2p+4,8)$.
  This integrates the bilinear forms exactly and approximates the
  non-polynomial forcing in Problem~1.
  \revision{The error due to quadrature in the forcing has not been analysed separately.}

  The first problem is given by
  \begin{align*}
     -\eps u''-(1+2s)u'+(2+s)u &+(1+s)u(s-2)-s u(s-1)\\
                               &+(s+\tfrac12)^2u(s+1)=1+\sin(\pi s),
     \qquad 0<s<3,
  \end{align*}
  with zero exterior data and zero endpoint traces.

  The second problem has positive shifts only:
  \[
   -\eps u''-u'+(2+s)u+u(s+1)+2u(s+2)=1+s,
   \qquad 0<s<3,
  \]
  with exterior data one and endpoint traces $u(0)=u(3)=1$.

\begin{figure}[htbp]
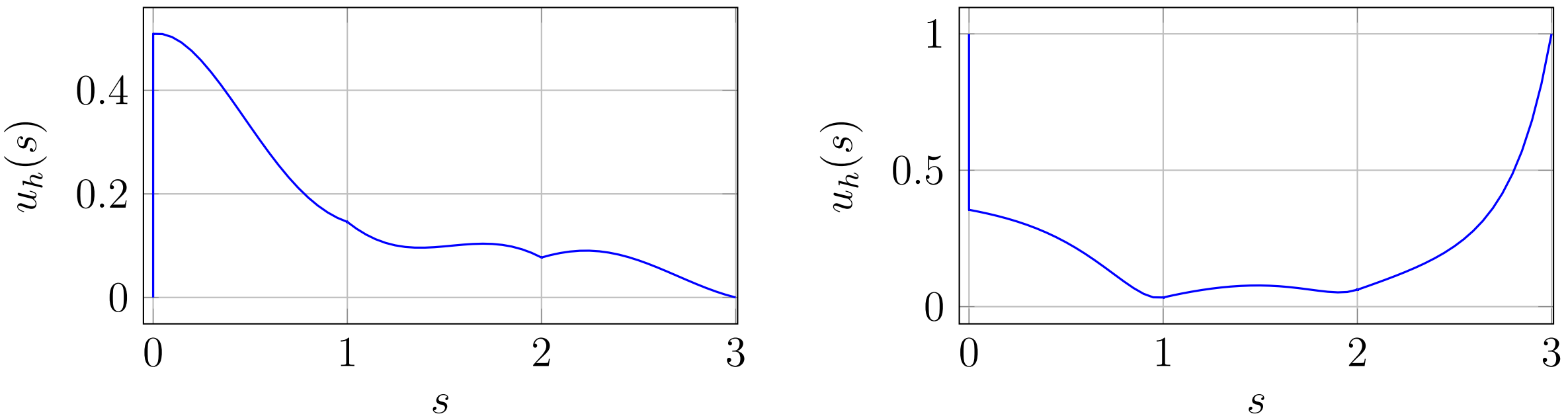

    \centering
    \begin{minipage}[t]{0.49\textwidth}
      \centering
      \resizebox{\linewidth}{!}{\input{example2_solution_tikz.tex}}
    \end{minipage}\hfill
    \begin{minipage}[t]{0.49\textwidth}
      \centering
      \resizebox{\linewidth}{!}{\input{example5_solution_tikz.tex}}
    \end{minipage}
    \caption{\protect\revision{Approximations of the exact solutions for Problem~1 (left) and
    Problem~2 (right), with $\eps=10^{-5}$.}}
    \label{fig:conv-solutions-tikz}
  \end{figure}

\begin{figure}[htbp]
    \centering
    \begin{minipage}[t]{0.49\textwidth}
      \centering
      \resizebox{\linewidth}{!}{\begin{tikzpicture}
\begin{axis}[width=0.95\linewidth,height=0.60\linewidth,xmin=-8,xmax=8,xtick={-8,-4,0,4,8},xlabel={$(s-1)/\varepsilon_{\mathrm{phys}}$},ylabel={$u_h'(s)$},yticklabel style={/pgf/number format/fixed,/pgf/number format/precision=6},grid=major]
\addplot[blue,semithick,no marks] coordinates {
(-8,-0.129700021115)
(-7.9,-0.12969903867)
(-7.8,-0.129698056225)
(-7.7,-0.129697073782)
(-7.6,-0.12969609134)
(-7.5,-0.1296951089)
(-7.4,-0.129694126461)
(-7.3,-0.129693144023)
(-7.2,-0.129692161587)
(-7.1,-0.129691179152)
(-7,-0.129690196718)
(-6.9,-0.129689214286)
(-6.8,-0.129688231855)
(-6.7,-0.129687249425)
(-6.6,-0.129686266997)
(-6.5,-0.12968528457)
(-6.4,-0.129684302144)
(-6.3,-0.12968331972)
(-6.2,-0.129682337297)
(-6.1,-0.129681354875)
(-6,-0.129680372455)
(-5.9,-0.129679390036)
(-5.8,-0.129678407619)
(-5.7,-0.129677425202)
(-5.6,-0.129676442788)
(-5.5,-0.129675460374)
(-5.4,-0.129674477962)
(-5.3,-0.129673495551)
(-5.2,-0.129672513141)
(-5.1,-0.129671530733)
(-5,-0.129670548327)
(-4.9,-0.129669565921)
(-4.8,-0.129668583517)
(-4.7,-0.129667601114)
(-4.6,-0.129666618713)
(-4.5,-0.129665636313)
(-4.4,-0.129664653914)
(-4.3,-0.129663671516)
(-4.2,-0.12966268912)
(-4.1,-0.129661706726)
(-4,-0.129660724332)
(-3.9,-0.12965974194)
(-3.8,-0.12965875955)
(-3.7,-0.12965777716)
(-3.6,-0.129656794772)
(-3.5,-0.129655812386)
(-3.4,-0.12965483)
(-3.3,-0.129653847616)
(-3.2,-0.129652865234)
(-3.1,-0.129651882852)
(-3,-0.129650900472)
(-2.9,-0.129649918094)
(-2.8,-0.129648935717)
(-2.7,-0.129647953341)
(-2.6,-0.129646970966)
(-2.5,-0.129645988593)
(-2.4,-0.129645006221)
(-2.3,-0.12964402385)
(-2.2,-0.129643041481)
(-2.1,-0.129642059113)
(-2,-0.129641076747)
(-1.9,-0.129640094382)
(-1.8,-0.129639112018)
(-1.7,-0.129638129655)
(-1.6,-0.129637147294)
(-1.5,-0.129636164934)
(-1.4,-0.129635182576)
(-1.3,-0.129634200219)
(-1.2,-0.129633217863)
(-1.1,-0.129632235509)
(-1,-0.129631253156)
(-0.9,-0.129630270804)
(-0.8,-0.129629288454)
(-0.7,-0.129628306105)
(-0.6,-0.129627323757)
(-0.5,-0.12962634141)
(-0.4,-0.129625359066)
(-0.3,-0.129624376722)
(-0.2,-0.12962339438)
(-0.1,-0.129622412039)
(0,-0.129621429699)
};
\addplot[blue,semithick,no marks] coordinates {
(0,-0.129621427506)
(0.1,-0.131851606071)
(0.2,-0.137475053198)
(0.3,-0.14523443603)
(0.4,-0.154233997571)
(0.5,-0.163842939888)
(0.6,-0.17362326337)
(0.7,-0.183277308039)
(0.8,-0.192608451238)
(0.9,-0.201493164524)
(1,-0.209859335329)
(1.1,-0.217671592603)
(1.2,-0.224919773638)
(1.3,-0.231611000374)
(1.4,-0.237763929646)
(1.5,-0.24340416817)
(1.6,-0.248561657034)
(1.7,-0.253268331406)
(1.8,-0.257556598983)
(1.9,-0.261458651163)
(2,-0.265005532652)
(2.1,-0.268226923421)
(2.2,-0.271150549641)
(2.3,-0.273802523501)
(2.4,-0.276206885697)
(2.5,-0.278385942685)
(2.6,-0.280360277742)
(2.7,-0.282148573548)
(2.8,-0.283768120164)
(2.9,-0.285234523937)
(3,-0.286562064895)
(3.1,-0.287763790227)
(3.2,-0.288851519115)
(3.3,-0.289835900068)
(3.4,-0.290726738051)
(3.5,-0.291532873176)
(3.6,-0.292262310395)
(3.7,-0.292922383174)
(3.8,-0.293519690633)
(3.9,-0.294060081244)
(4,-0.294549005339)
(4.1,-0.294991262257)
(4.2,-0.295391430147)
(4.3,-0.295753398212)
(4.4,-0.296080823755)
(4.5,-0.296376973623)
(4.6,-0.296644872054)
(4.7,-0.296887176111)
(4.8,-0.297106374754)
(4.9,-0.297304564854)
(5,-0.297483881004)
(5.1,-0.297645996092)
(5.2,-0.297792539932)
(5.3,-0.297925037798)
(5.4,-0.298044930212)
(5.5,-0.298153324984)
(5.6,-0.298251283821)
(5.7,-0.298339813016)
(5.8,-0.298419883009)
(5.9,-0.298492214875)
(6,-0.298557564616)
(6.1,-0.298616601969)
(6.2,-0.298669884913)
(6.3,-0.298718012869)
(6.4,-0.298761486541)
(6.5,-0.298800798017)
(6.6,-0.2988362303)
(6.7,-0.298868183047)
(6.8,-0.298897014232)
(6.9,-0.298923027411)
(7,-0.298946420662)
(7.1,-0.298967509414)
(7.2,-0.298986462411)
(7.3,-0.299003575929)
(7.4,-0.299018928781)
(7.5,-0.299032777548)
(7.6,-0.299045202322)
(7.7,-0.299056366086)
(7.8,-0.299066360574)
(7.9,-0.299075329618)
(8,-0.299083361286)
};
\end{axis}
\end{tikzpicture}}
    \end{minipage}\hfill
    \begin{minipage}[t]{0.49\textwidth}
      \centering
      \resizebox{\linewidth}{!}{\begin{tikzpicture}
\begin{axis}[width=0.95\linewidth,height=0.60\linewidth,xmin=-8,xmax=8,xtick={-8,-4,0,4,8},xlabel={$(s-2)/\varepsilon_{\mathrm{phys}}$},ylabel={$u_h'(s)$},yticklabel style={/pgf/number format/fixed,/pgf/number format/precision=6},grid=major]
\addplot[blue,semithick,no marks] coordinates {
(-8,-0.196528004071)
(-7.9,-0.196528788653)
(-7.8,-0.196529573235)
(-7.7,-0.196530357817)
(-7.6,-0.1965311424)
(-7.5,-0.196531926982)
(-7.4,-0.196532711564)
(-7.3,-0.196533496147)
(-7.2,-0.196534280729)
(-7.1,-0.196535065312)
(-7,-0.196535849895)
(-6.9,-0.196536634478)
(-6.8,-0.19653741906)
(-6.7,-0.196538203643)
(-6.6,-0.196538988226)
(-6.5,-0.196539772809)
(-6.4,-0.196540557393)
(-6.3,-0.196541341976)
(-6.2,-0.196542126559)
(-6.1,-0.196542911142)
(-6,-0.196543695726)
(-5.9,-0.196544480309)
(-5.8,-0.196545264893)
(-5.7,-0.196546049477)
(-5.6,-0.19654683406)
(-5.5,-0.196547618644)
(-5.4,-0.196548403228)
(-5.3,-0.196549187812)
(-5.2,-0.196549972396)
(-5.1,-0.19655075698)
(-5,-0.196551541564)
(-4.9,-0.196552326148)
(-4.8,-0.196553110732)
(-4.7,-0.196553895317)
(-4.6,-0.196554679901)
(-4.5,-0.196555464485)
(-4.4,-0.19655624907)
(-4.3,-0.196557033654)
(-4.2,-0.196557818239)
(-4.1,-0.196558602824)
(-4,-0.196559387409)
(-3.9,-0.196560171993)
(-3.8,-0.196560956578)
(-3.7,-0.196561741163)
(-3.6,-0.196562525748)
(-3.5,-0.196563310334)
(-3.4,-0.196564094919)
(-3.3,-0.196564879504)
(-3.2,-0.196565664089)
(-3.1,-0.196566448675)
(-3,-0.19656723326)
(-2.9,-0.196568017846)
(-2.8,-0.196568802431)
(-2.7,-0.196569587017)
(-2.6,-0.196570371603)
(-2.5,-0.196571156189)
(-2.4,-0.196571940775)
(-2.3,-0.196572725361)
(-2.2,-0.196573509947)
(-2.1,-0.196574294533)
(-2,-0.196575079119)
(-1.9,-0.196575863705)
(-1.8,-0.196576648291)
(-1.7,-0.196577432878)
(-1.6,-0.196578217464)
(-1.5,-0.196579002051)
(-1.4,-0.196579786637)
(-1.3,-0.196580571224)
(-1.2,-0.196581355811)
(-1.1,-0.196582140398)
(-1,-0.196582924984)
(-0.9,-0.196583709571)
(-0.8,-0.196584494158)
(-0.7,-0.196585278745)
(-0.6,-0.196586063332)
(-0.5,-0.19658684792)
(-0.4,-0.196587632507)
(-0.3,-0.196588417094)
(-0.2,-0.196589201682)
(-0.1,-0.196589986269)
(0,-0.196590770857)
};
\addplot[blue,semithick,no marks] coordinates {
(0,-0.196590771899)
(0.1,-0.190305891214)
(0.2,-0.175659531786)
(0.3,-0.156972697121)
(0.4,-0.136768133409)
(0.5,-0.116487196821)
(0.6,-0.0969237984391)
(0.7,-0.0784867464099)
(0.8,-0.0613582154037)
(0.9,-0.0455891985912)
(1,-0.0311568024335)
(1.1,-0.0179984042188)
(1.2,-0.00603185407817)
(1.3,0.00483244145289)
(1.4,0.0146849966841)
(1.5,0.0236133502331)
(1.6,0.0317001496442)
(1.7,0.0390223258873)
(1.8,0.0456506242626)
(1.9,0.051649896428)
(2,0.057079278864)
(2.1,0.0619926280342)
(2.2,0.0664387539728)
(2.3,0.0704619674943)
(2.4,0.0741024159361)
(2.5,0.0773964474356)
(2.6,0.0803770615021)
(2.7,0.0830739706289)
(2.8,0.0855142328364)
(2.9,0.0877222581767)
(3,0.0897201065673)
(3.1,0.0915277253953)
(3.2,0.093163347221)
(3.3,0.0946432661731)
(3.4,0.0959823061712)
(3.5,0.0971938730218)
(3.6,0.0982900917297)
(3.7,0.0992819927633)
(3.8,0.100179443136)
(3.9,0.100991473068)
(4,0.101726177847)
(4.1,0.102390945423)
(4.2,0.102992382366)
(4.3,0.103536539769)
(4.4,0.104028907605)
(4.5,0.104474332882)
(4.6,0.104877362028)
(4.7,0.105241986923)
(4.8,0.105571951601)
(4.9,0.105870410451)
(5,0.106140420772)
(5.1,0.106384692946)
(5.2,0.106605733163)
(5.3,0.106805696385)
(5.4,0.106986576691)
(5.5,0.107150189579)
(5.6,0.107298197574)
(5.7,0.107432056684)
(5.8,0.107553173322)
(5.9,0.107662736904)
(6,0.107761839405)
(6.1,0.107851482957)
(6.2,0.107932555024)
(6.3,0.108005898073)
(6.4,0.108072211908)
(6.5,0.108132184745)
(6.6,0.108186417259)
(6.7,0.108235482126)
(6.8,0.108279820764)
(6.9,0.108319895575)
(7,0.108356126817)
(7.1,0.108388870314)
(7.2,0.108418467687)
(7.3,0.10844522668)
(7.4,0.108469383791)
(7.5,0.108491234016)
(7.6,0.108510967344)
(7.7,0.108528788667)
(7.8,0.108544911258)
(7.9,0.108559411427)
(8,0.108572536148)
};
\end{axis}
\end{tikzpicture}}
    \end{minipage}
    \caption{\protect\revision{Approximations of the first derivative of the exact solution for
    Problem~1 near $s=1$ (left) and $s=2$ (right), with $\eps=10^{-5}$.}}
    \label{fig:dxconv-solutions-tikz}
  \end{figure}
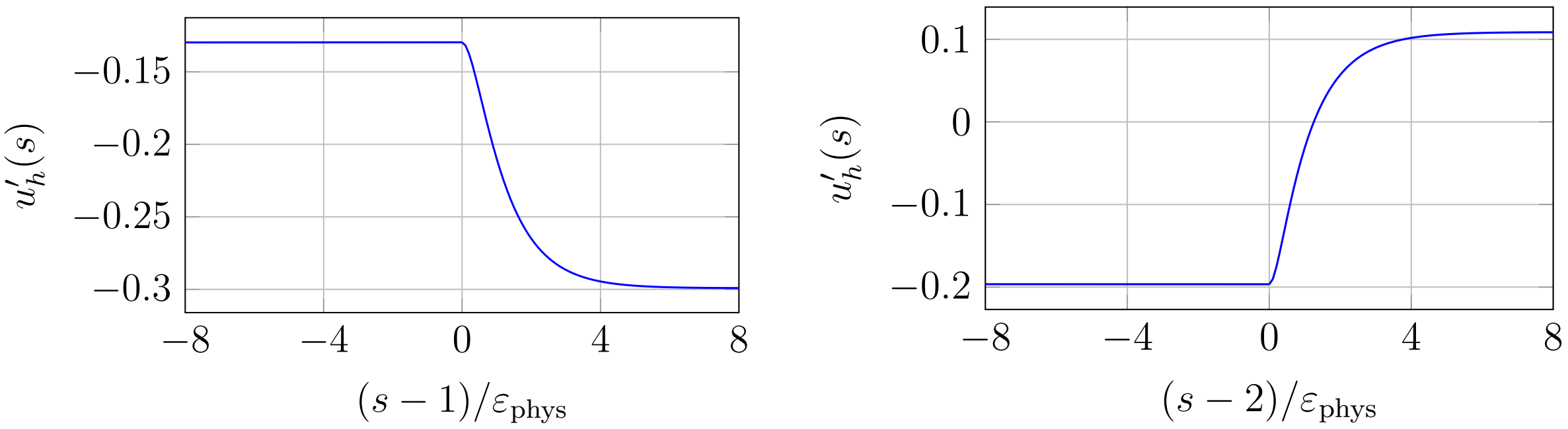

  In both problems continuity of $u$ and $u'$ at the internal cell boundaries is imposed.
  \revision{The following figures use numerical approximations of the exact
  solutions and their derivatives to illustrate the layer structure.}
  Figure~\ref{fig:conv-solutions-tikz}
  shows the outflow layers at $s=0$ for $\eps=10^{-5}$.
  To describe the interior layers, let $u_0$ denote the unfolded
  reduced solution and write
  $[w]_j=w(j^+)-w(j^-)$ for the jump at $s=j$.
  In the first problem, the shifts $s-1$ and $s-2$ carry the mismatch
  between $u_0(0^+)$ and the zero exterior value to $s=1$ and $s=2$,
  respectively. The reduced equation gives
  \[
    [u_0']_1=-u_0(0^+)/3,\qquad [u_0']_2=3/5\cdot u_0(0^+).
  \]
  Solving the reduced transmission problem numerically gives
  $u_0(0^+)\approx 0.508876$. These nonzero jumps give interior layers of
  amplitude and width $\ord{\eps}$ in $u$ immediately to the right of both interfaces,
  as in Remark~\ref{rem:conv-leading-profiles}. Figure~\ref{fig:dxconv-solutions-tikz}
  shows the layers in the first derivative.

\begin{figure}[htbp]
    \centering
    \begin{minipage}[t]{0.49\textwidth}
      \centering
      \resizebox{\linewidth}{!}{
\begin{tikzpicture}
\begin{axis}[width=0.95\linewidth,height=0.60\linewidth,xmin=-8,xmax=8,xtick={-8,-4,0,4,8},xlabel={$(s-1)/\varepsilon_{\mathrm{phys}}$},ylabel={$u_h''(s)$},yticklabel style={/pgf/number format/fixed,/pgf/number format/precision=2},grid=major]
\addplot[blue,semithick,no marks] coordinates {
(-8,7.76325034284)
(-7.9,7.76331798664)
(-7.8,7.76338563093)
(-7.7,7.76345327576)
(-7.6,7.76352092107)
(-7.5,7.76358856698)
(-7.4,7.76365621347)
(-7.3,7.76372386038)
(-7.2,7.76379150782)
(-7.1,7.76385915584)
(-7,7.76392680431)
(-6.9,7.76399445339)
(-6.8,7.7640621029)
(-6.7,7.76412975299)
(-6.6,7.76419740367)
(-6.5,7.76426505482)
(-6.4,7.76433270646)
(-6.3,7.7644003587)
(-6.2,7.76446801141)
(-6.1,7.76453566469)
(-6,7.76460331848)
(-5.9,7.76467097279)
(-5.8,7.76473862767)
(-5.7,7.76480628302)
(-5.6,7.7648739389)
(-5.5,7.76494159536)
(-5.4,7.76500925226)
(-5.3,7.76507690974)
(-5.2,7.76514456775)
(-5.1,7.7652122263)
(-5,7.76527988533)
(-4.9,7.76534754501)
(-4.8,7.76541520504)
(-4.7,7.76548286572)
(-4.6,7.76555052691)
(-4.5,7.76561818858)
(-4.4,7.76568585086)
(-4.3,7.76575351364)
(-4.2,7.76582117692)
(-4.1,7.76588884075)
(-4,7.76595650513)
(-3.9,7.76602417001)
(-3.8,7.76609183539)
(-3.7,7.76615950135)
(-3.6,7.76622716785)
(-3.5,7.76629483479)
(-3.4,7.76636250235)
(-3.3,7.76643017042)
(-3.2,7.76649783907)
(-3.1,7.76656550809)
(-3,7.76663317781)
(-2.9,7.76670084806)
(-2.8,7.76676851868)
(-2.7,7.76683618995)
(-2.6,7.76690386171)
(-2.5,7.76697153397)
(-2.4,7.76703920689)
(-2.3,7.76710688029)
(-2.2,7.76717455411)
(-2.1,7.76724222857)
(-2,7.76730990357)
(-1.9,7.76737757908)
(-1.8,7.76744525504)
(-1.7,7.76751293166)
(-1.6,7.76758060872)
(-1.5,7.76764828632)
(-1.4,7.76771596451)
(-1.3,7.76778364324)
(-1.2,7.76785132239)
(-1.1,7.76791900214)
(-1,7.76798668243)
(-0.9,7.76805436327)
(-0.8,7.76812204462)
(-0.7,7.7681897265)
(-0.6,7.76825740889)
(-0.5,7.76832509188)
(-0.4,7.76839277532)
(-0.3,7.76846045936)
(-0.2,7.76852814388)
(-0.1,7.76859582898)
(0,7.76866351457)
};
\addplot[blue,semithick,no marks] coordinates {
(0,7.76866351458)
(0.1,7.00746662643)
(0.2,6.31870958008)
(0.3,5.69549858478)
(0.4,5.1315959006)
(0.5,4.62135740812)
(0.6,4.15967611416)
(0.7,3.7419310365)
(0.8,3.3639409525)
(0.9,3.02192254844)
(1,2.71245255209)
(1.1,2.43243347014)
(1.2,2.17906258413)
(1.3,1.94980389859)
(1.4,1.74236275813)
(1.5,1.55466287939)
(1.6,1.38482557057)
(1.7,1.23115092685)
(1.8,1.09210081605)
(1.9,0.966283483575)
(2,0.852439622187)
(2.1,0.74942976746)
(2.2,0.656222893158)
(2.3,0.571886091197)
(2.4,0.49557523461)
(2.5,0.426526528211)
(2.6,0.364048864071)
(2.7,0.307516903988)
(2.8,0.256364820705)
(2.9,0.210080634086)
(3,0.168201087158)
(3.1,0.130307009089)
(3.2,0.0960191197219)
(3.3,0.0649942334341)
(3.4,0.0369218240925)
(3.5,0.0115209170287)
(3.6,-0.0114627233094)
(3.7,-0.0322591378887)
(3.8,-0.0510764756961)
(3.9,-0.0681030770444)
(4,-0.0835093587198)
(4.1,-0.0974495196593)
(4.2,-0.110063084346)
(4.3,-0.121476299295)
(4.4,-0.13180339668)
(4.5,-0.141147737712)
(4.6,-0.149602847122)
(4.7,-0.157253349309)
(4.8,-0.164175815318)
(4.9,-0.170439529262)
(5,-0.176107181771)
(5.1,-0.181235497476)
(5.2,-0.185875802769)
(5.3,-0.190074539536)
(5.4,-0.193873729962)
(5.5,-0.197311397182)
(5.6,-0.200421945817)
(5.7,-0.203236506366)
(5.8,-0.205783246734)
(5.9,-0.208087654247)
(6,-0.210172790691)
(6.1,-0.212059523158)
(6.2,-0.213766732909)
(6.3,-0.215311504359)
(6.4,-0.216709296078)
(6.5,-0.217974095487)
(6.6,-0.219118558917)
(6.7,-0.22015413822)
(6.8,-0.221091195435)
(6.9,-0.221939106496)
(7,-0.22270635506)
(7.1,-0.223400617433)
(7.2,-0.224028839407)
(7.3,-0.224597305759)
(7.4,-0.225111703187)
(7.5,-0.225577177188)
(7.6,-0.225998383602)
(7.7,-0.22637953519)
(7.8,-0.226724443794)
(7.9,-0.227036558509)
(8,-0.227319000193)
};
\end{axis}
\end{tikzpicture}}
    \end{minipage}\hfill
    \begin{minipage}[t]{0.49\textwidth}
      \centering
      \resizebox{\linewidth}{!}{
\begin{tikzpicture}
\begin{axis}[width=0.95\linewidth,height=0.60\linewidth,xmin=-8,xmax=8,xtick={-8,-4,0,4,8},xlabel={$(s-2)/\varepsilon_{\mathrm{phys}}$},ylabel={$u_h''(s)$},yticklabel style={/pgf/number format/fixed,/pgf/number format/precision=2},grid=major]
\addplot[blue,semithick,no marks] coordinates {
(-8,4.04965053326)
(-7.9,4.04968721686)
(-7.8,4.04972390073)
(-7.7,4.04976058491)
(-7.6,4.04979726939)
(-7.5,4.04983395415)
(-7.4,4.04987063919)
(-7.3,4.04990732455)
(-7.2,4.04994401015)
(-7.1,4.04998069609)
(-7,4.05001738233)
(-6.9,4.05005406884)
(-6.8,4.05009075566)
(-6.7,4.05012744276)
(-6.6,4.05016413014)
(-6.5,4.05020081781)
(-6.4,4.0502375058)
(-6.3,4.05027419409)
(-6.2,4.05031088262)
(-6.1,4.05034757149)
(-6,4.05038426063)
(-5.9,4.05042095011)
(-5.8,4.05045763984)
(-5.7,4.05049432988)
(-5.6,4.05053102021)
(-5.5,4.0505677108)
(-5.4,4.05060440172)
(-5.3,4.05064109293)
(-5.2,4.05067778442)
(-5.1,4.0507144762)
(-5,4.05075116831)
(-4.9,4.05078786068)
(-4.8,4.05082455335)
(-4.7,4.05086124633)
(-4.6,4.05089793959)
(-4.5,4.05093463313)
(-4.4,4.05097132696)
(-4.3,4.05100802112)
(-4.2,4.05104471555)
(-4.1,4.05108141029)
(-4,4.05111810531)
(-3.9,4.05115480063)
(-3.8,4.05119149622)
(-3.7,4.05122819215)
(-3.6,4.05126488835)
(-3.5,4.05130158483)
(-3.4,4.05133828164)
(-3.3,4.05137497872)
(-3.2,4.0514116761)
(-3.1,4.05144837378)
(-3,4.05148507174)
(-2.9,4.05152177002)
(-2.8,4.05155846858)
(-2.7,4.05159516741)
(-2.6,4.05163186658)
(-2.5,4.05166856602)
(-2.4,4.05170526576)
(-2.3,4.05174196577)
(-2.2,4.05177866611)
(-2.1,4.05181536673)
(-2,4.05185206768)
(-1.9,4.05188876889)
(-1.8,4.05192547038)
(-1.7,4.05196217218)
(-1.6,4.0519988743)
(-1.5,4.05203557671)
(-1.4,4.0520722794)
(-1.3,4.05210898238)
(-1.2,4.05214568567)
(-1.1,4.05218238924)
(-1,4.05221909313)
(-0.9,4.0522557973)
(-0.8,4.05229250175)
(-0.7,4.05232920652)
(-0.6,4.05236591159)
(-0.5,4.05240261694)
(-0.4,4.05243932259)
(-0.3,4.05247602855)
(-0.2,4.0525127348)
(-0.1,4.05254944132)
(0,4.05258614817)
};
\addplot[blue,semithick,no marks] coordinates {
(0,4.05258614816)
(0.1,3.67199056495)
(0.2,3.32761488482)
(0.3,3.01601219771)
(0.4,2.73406362191)
(0.5,2.47894708852)
(0.6,2.24810909389)
(0.7,2.03923914168)
(0.8,1.8502466169)
(0.9,1.6792398603)
(1,1.52450723444)
(1.1,1.38449999229)
(1.2,1.25781677493)
(1.3,1.14318958559)
(1.4,1.03947109797)
(1.5,0.945623172188)
(1.6,0.86070646447)
(1.7,0.783871024718)
(1.8,0.714347789341)
(1.9,0.651440883634)
(2,0.594520656658)
(2.1,0.543017378885)
(2.2,0.496415539902)
(2.3,0.454248688361)
(2.4,0.416094763381)
(2.5,0.381571869967)
(2.6,0.350334456631)
(2.7,0.322069856726)
(2.8,0.296495158911)
(2.9,0.273354375391)
(3,0.252415879812)
(3.1,0.233470088776)
(3.2,0.216327364175)
(3.3,0.200816115029)
(3.4,0.186781080008)
(3.5,0.17408177343)
(3.6,0.162591079086)
(3.7,0.152193977948)
(3.8,0.142786396903)
(3.9,0.134274167091)
(4,0.126572081316)
(4.1,0.119603041263)
(4.2,0.113297285759)
(4.3,0.107591692522)
(4.4,0.102429146392)
(4.5,0.0977579676459)
(4.6,0.0935313947042)
(4.7,0.0897071161465)
(4.8,0.0862468471141)
(4.9,0.08311594622)
(5,0.0802830687485)
(5.1,0.077719852945)
(5.2,0.0754006361292)
(5.3,0.0733021978477)
(5.4,0.0714035274407)
(5.5,0.0696856137627)
(5.6,0.0681312548823)
(5.7,0.0667248859082)
(5.8,0.0654524232147)
(5.9,0.0643011234369)
(6,0.0632594559624)
(6.1,0.0623169875175)
(6.2,0.0614642776814)
(6.3,0.0606927844871)
(6.4,0.0599947788477)
(6.5,0.0593632672435)
(6.6,0.0587919216755)
(6.7,0.058275016368)
(6.8,0.0578073704766)
(6.9,0.0573842961399)
(7,0.0570015516649)
(7.1,0.0566552990133)
(7.2,0.0563420653882)
(7.3,0.0560587085113)
(7.4,0.0558023851155)
(7.5,0.0555705225169)
(7.6,0.0553607928916)
(7.7,0.0551710899244)
(7.8,0.0549995077564)
(7.9,0.0548443218951)
(8,0.0547039719689)
};
\end{axis}
\end{tikzpicture}}
    \end{minipage}
    \caption{\protect\revision{Approximations of the second derivative of the exact solution for
    Problem~2 near $s=1$ (left) and $s=2$ (right), with $\eps=10^{-5}$.}}
    \label{fig:d2xconv-solutions-tikz}
  \end{figure}
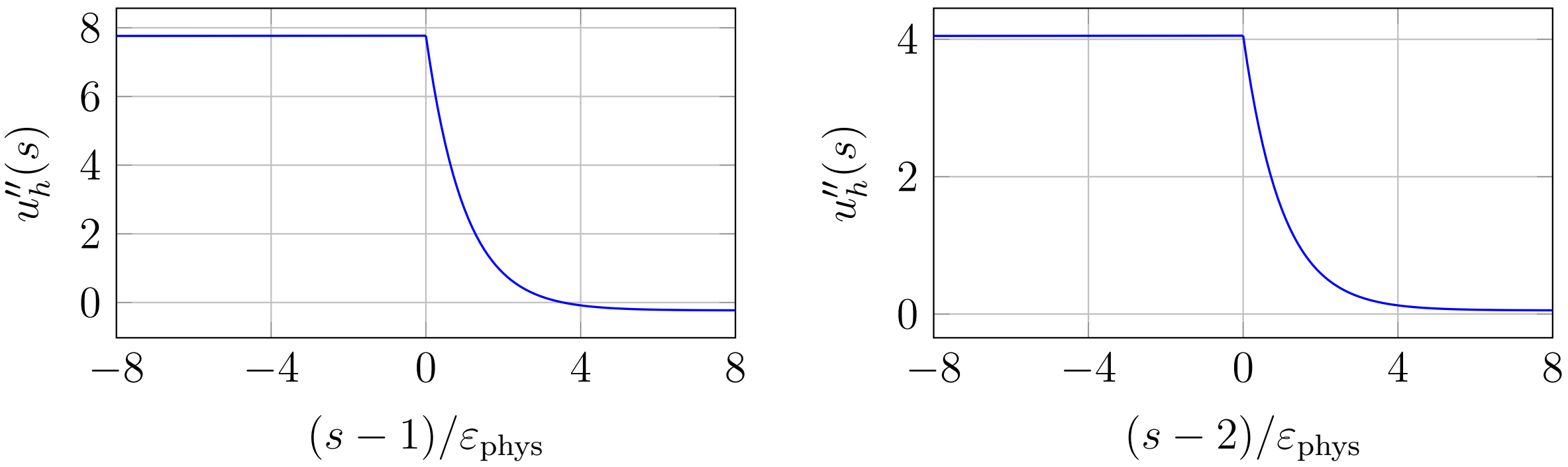

  In the second problem, $u_0(3^-)=1$ agrees with the constant exterior
  value, so $[u_0']_1=[u_0']_2=0$. The reduced equation gives
  $u_0'(3^-)=4$, whereas the exterior derivative is zero. Differentiating
  the reduced equation gives
  \[
    [u_0'']_1=-8,\qquad [u_0'']_2=-4.
  \]
  Here the shifts $s+2$ and $s+1$ carry the exterior derivative mismatch
  to $s=1$ and $s=2$, respectively.
  The leading $\ord{\eps}$ profiles vanish by
  Remark~\ref{rem:conv-leading-profiles}. On each closed cell the
  regular part converges to $u_0$ in $C^2$, by $C^1$ convergence and
  the uniform $C^3$ bound. The full equation gives continuity of $u''$
  at both interfaces because the extended values of $u$ are continuous.
  The layer tails from the preceding cells are exponentially small,
  so $E_{\eps,i}''(0)\to-[u_0'']_{i-1}$ for $i=2,3$.
  We set $\phi_{\eps,i}(y)=\eps^{-2}E_{\eps,i}(\eps y)$. The uniform
  bound on $\phi_{\eps,i}'''$ and the nonzero limit of
  $\phi_{\eps,i}''(0)$ give $\phi_{\eps,i}''\geq c>0$ on a common
  interval $[0,2d]$ for sufficiently small $\eps$ and some fixed $d>0$.
  The second difference at $0,d,2d$ is then at least $cd^2$.
  {
  At least one of the values of $|\phi_{\eps,i}|$ at $0,d,2d$ is
  therefore at least $cd^2/4$. Together with the upper bound from
  Remark~\ref{rem:conv-leading-profiles}, this gives
  \[
    \sup_{0\leq x\leq 2d\eps}|E_{\eps,i}(x)|\asymp\eps^2,
    \qquad i=2,3,
  \]
  for all sufficiently small $\eps$. Thus the order of the interior-layer
  amplitudes is sharp for Problem~2.
  }
  Figure~\ref{fig:d2xconv-solutions-tikz}
  shows the layers in the second derivative.

  Using $v_i(x)=u(x+i-1)$ for $0<x<1$ and $i\in\{1,2,3\}$, we can write the folded
  systems for $V=(v_1,v_2,v_3)^\top$ as
  \[
    -\eps V''(x)-B(x)V'(x)+C(x)V(x)=G(x),
    \qquad 0<x<1,
  \]
  with transmission conditions
  \[
    v_i(1)=v_{i+1}(0),\qquad v_i'(1)=v_{i+1}'(0),
    \qquad i\in\{1,2\}.
  \]
  Then the folded coefficients and data for the first problem are
  \begin{align*}
    B(x)&=\operatorname{diag}(1+2x,\,3+2x,\,5+2x),
    \qquad
    C(x)= \begin{pmatrix}[c]
            2+x & (x+\tfrac12)^2 & 0\\
            -(x+1) & 3+x & (x+\tfrac32)^2\\
            x+3 & -(x+2) & 4+x
          \end{pmatrix},\\
    G(x)&=\begin{pmatrix}
            1+\sin(\pi x)\\
            1-\sin(\pi x)\\
            1+\sin(\pi x)
          \end{pmatrix},
          \qquad v_1(0)=v_3(1)=0.
  \end{align*}
  For the second problem we obtain
  \begin{align*}
    B(x)&=I,\quad
    C(x)= \begin{pmatrix}
            2+x & 1 & 2\\
            0 & 3+x & 1\\
            0 & 0 & 4+x
          \end{pmatrix},
    \quad
    G(x)=\begin{pmatrix}
            1+x\\
            x\\
            x
          \end{pmatrix},
          \quad v_1(0)=v_3(1)=1.
  \end{align*}

  We verify \eqref{eq:conv-fem-coercive} for both examples.
  For Problem~1, set $Q(x)=C_s(x)+B'(x)/2-2I$ and write
  \begin{align*}
    Q(x)&=(1-x)^2Q_0+2x(1-x)Q_1+x^2Q_2,\\
    Q_0&=Q(0),\qquad Q_2=Q(1),\qquad
    Q_1=2Q(1/2)-(Q_0+Q_2)/2.
  \end{align*}
  The leading principal minors of the coefficient matrices are
  \[
  \begin{array}{c|ccc}
      & \text{order }1 & \text{order }2 & \text{order }3\\
    \hline
    Q_0 & 1   & 119/64 & 59/64\\
    Q_1 & 3/2 & 231/64 & 457/128\\
    Q_2 & 2   & 383/64 & 239/32
  \end{array}
  \]
  and hence $Q(x)$ is positive definite on $[0,1]$.
  For Problem~2, $C_s(x)=C_s(0)+xI$ and $B'=0$. The leading principal
  minors of $C_s(0)-\tfrac32 I$ are $\tfrac12$, $\tfrac12$ and $\tfrac18$.
  Thus we can take $\gamma=2$ for Problem~1 and $\gamma=\tfrac32$ for Problem~2.

\subsection{Convergence and dependence on diffusion}
  We write $V_N=V_{\mathcal T}$ for the mesh corresponding to $N$.
  We measure convergence against a numerical reference. For each problem we compute a
  reference solution using degree $5$ and $N=2048$ on the Bakhvalov mesh, with the
  same degree-dependent choice of $\alpha$. The tables report the energy
  \emph{difference} $E_N=\norm{V_N-V_{\rm ref}}{\eps}$, where integration is performed
  on the union of the two meshes. An independent degree-$4$ reference with
  $N=2048$ on the Bakhvalov--Shishkin mesh differs from the primary reference
  \revision{for $\eps=10^{-5}$} in energy norm by $6.92\cdot 10^{-11}$ and $4.06\cdot 10^{-11}$,
  respectively. These differences provide a numerical check on reference
  sensitivity. The observed orders are $\log_2(E_{N/2}/E_N)$, where $N$
  is the nominal number of elements per cell before any subdivision.

  To examine the dependence on diffusion, we take $p=2$, $N=128$ and
  compute a separate reference solution for each
  $\eps\in\{10^{-2},10^{-4},10^{-6},10^{-8}\}$. The Bakhvalov mesh has
  $128$ elements per cell and the Bakhvalov--Shishkin mesh has up to
  $142$ after subdivision. 
  Table~\ref{tab:conv-param} shows that the energy differences stabilise as
  $\eps$ decreases over the tested range.
  \begin{table}[tbp]
    \centering
    \small
    \begin{tabular}{c|rr}
      $\eps$ & Bakhvalov--Shishkin mesh & Bakhvalov mesh\\
      \hline
      \multicolumn{3}{c}{Problem~1}\\
      \hline\rule{0pt}{12pt}%
      $10^{-2}$ & $5.275\cdot 10^{-4}$ & $2.851\cdot 10^{-4}$\\
      $10^{-4}$ & $5.083\cdot 10^{-4}$ & $6.170\cdot 10^{-4}$\\
      $10^{-6}$ & $5.081\cdot 10^{-4}$ & $6.233\cdot 10^{-4}$\\
      $10^{-8}$ & $5.081\cdot 10^{-4}$ & $6.233\cdot 10^{-4}$\\
      \hline
      \multicolumn{3}{c}{Problem~2}\\
      \hline\rule{0pt}{12pt}%
      $10^{-2}$ & $6.688\cdot 10^{-4}$ & $1.533\cdot 10^{-3}$\\
      $10^{-4}$ & $6.450\cdot 10^{-4}$ & $1.449\cdot 10^{-3}$\\
      $10^{-6}$ & $6.446\cdot 10^{-4}$ & $1.431\cdot 10^{-3}$\\
      $10^{-8}$ & $6.446\cdot 10^{-4}$ & $1.431\cdot 10^{-3}$\\
      \end{tabular}
    \caption{Energy differences for Problem~1 (top) and Problem~2 (bottom) at $p=2$ and $N=128$.}
    \label{tab:conv-param}
  \end{table}

  For $\eps=10^{-5}$, Tables~\ref{tab:conv-e1-m1} and
  \ref{tab:conv-e2-m1} give convergence results under mesh refinement.
  \begin{table}[tb]
    \centering
    \small
    \begin{tabular}{r|cc|cc|cc}
      & \multicolumn{2}{c|}{$p=1$} & \multicolumn{2}{c|}{$p=2$} & \multicolumn{2}{c}{$p=3$}\\
      $N$ & $E_N$ & order & $E_N$ & order & $E_N$ & order\\
      \hline
      \multicolumn{7}{c}{Bakhvalov--Shishkin mesh}\\
      \hline\rule{0pt}{12pt}%
        32 & $5.361\cdot 10^{-2}$ & -- & $7.630\cdot 10^{-3}$ & -- & $1.103\cdot 10^{-3}$ & --\\
        64 & $2.730\cdot 10^{-2}$ & 0.97 & $1.994\cdot 10^{-3}$ & 1.94 & $1.485\cdot 10^{-4}$ & 2.89\\
       128 & $1.377\cdot 10^{-2}$ & 0.99 & $5.081\cdot 10^{-4}$ & 1.97 & $1.914\cdot 10^{-5}$ & 2.96\\
       256 & $6.913\cdot 10^{-3}$ & 0.99 & $1.281\cdot 10^{-4}$ & 1.99 & $2.426\cdot 10^{-6}$ & 2.98\\
       512 & $3.464\cdot 10^{-3}$ & 1.00 & $3.216\cdot 10^{-5}$ & 1.99 & $3.051\cdot 10^{-7}$ & 2.99\\
      1024 & $1.733\cdot 10^{-3}$ & 1.00 & $8.055\cdot 10^{-6}$ & 2.00 & $3.826\cdot 10^{-8}$ & 3.00\\
      \hline
      \multicolumn{7}{c}{Bakhvalov mesh}\\
      \hline\rule{0pt}{12pt}%
        32 & $3.268\cdot 10^{-2}$ & -- & $9.445\cdot 10^{-3}$ & -- & $1.812\cdot 10^{-3}$ & --\\
        64 & $1.576\cdot 10^{-2}$ & 1.05 & $2.489\cdot 10^{-3}$ & 1.92 & $5.997\cdot 10^{-5}$ & 4.92\\
       128 & $7.908\cdot 10^{-3}$ & 1.00 & $6.226\cdot 10^{-4}$ & 2.00 & $3.755\cdot 10^{-6}$ & 4.00\\
       256 & $3.913\cdot 10^{-3}$ & 1.01 & $1.561\cdot 10^{-4}$ & 2.00 & $3.973\cdot 10^{-7}$ & 3.24\\
       512 & $1.952\cdot 10^{-3}$ & 1.00 & $3.907\cdot 10^{-5}$ & 2.00 & $5.148\cdot 10^{-8}$ & 2.95\\
      1024 & $9.761\cdot 10^{-4}$ & 1.00 & $9.645\cdot 10^{-6}$ & 2.02 & $5.949\cdot 10^{-9}$ & 3.11\\
    \end{tabular}
    \caption{Energy differences and observed orders for Problem~1 at
    $\eps=10^{-5}$ on Bakhvalov--Shishkin meshes (top) and Bakhvalov meshes (bottom).}
    \label{tab:conv-e1-m1}
  \end{table}
  \begin{table}[tb]
    \centering
    \small
    \begin{tabular}{r|cc|cc|cc}
      & \multicolumn{2}{c|}{$p=1$} & \multicolumn{2}{c|}{$p=2$} & \multicolumn{2}{c}{$p=3$}\\
      $N$ & $E_N$ & order & $E_N$ & order & $E_N$ & order\\
      \hline
      \multicolumn{7}{c}{Bakhvalov--Shishkin mesh}\\
      \hline\rule{0pt}{12pt}%
        32 & $6.802\cdot 10^{-2}$ & -- & $9.682\cdot 10^{-3}$ & -- & $1.398\cdot 10^{-3}$ & --\\
        64 & $3.462\cdot 10^{-2}$ & 0.97 & $2.530\cdot 10^{-3}$ & 1.94 & $1.882\cdot 10^{-4}$ & 2.89\\
       128 & $1.745\cdot 10^{-2}$ & 0.99 & $6.447\cdot 10^{-4}$ & 1.97 & $2.427\cdot 10^{-5}$ & 2.96\\
       256 & $8.762\cdot 10^{-3}$ & 0.99 & $1.626\cdot 10^{-4}$ & 1.99 & $3.075\cdot 10^{-6}$ & 2.98\\
       512 & $4.390\cdot 10^{-3}$ & 1.00 & $4.081\cdot 10^{-5}$ & 1.99 & $3.868\cdot 10^{-7}$ & 2.99\\
      1024 & $2.197\cdot 10^{-3}$ & 1.00 & $1.021\cdot 10^{-5}$ & 2.00 & $4.849\cdot 10^{-8}$ & 3.00\\
      \hline
      \multicolumn{7}{c}{Bakhvalov mesh}\\
      \hline\rule{0pt}{12pt}%
        32 & $6.397\cdot 10^{-2}$ & -- & $2.126\cdot 10^{-2}$ & -- & $7.993\cdot 10^{-3}$ & --\\
        64 & $2.482\cdot 10^{-2}$ & 1.37 & $5.639\cdot 10^{-3}$ & 1.91 & $9.532\cdot 10^{-4}$ & 3.07\\
       128 & $1.068\cdot 10^{-2}$ & 1.22 & $1.432\cdot 10^{-3}$ & 1.98 & $7.588\cdot 10^{-5}$ & 3.65\\
       256 & $5.054\cdot 10^{-3}$ & 1.08 & $3.606\cdot 10^{-4}$ & 1.99 & $5.142\cdot 10^{-6}$ & 3.88\\
       512 & $2.489\cdot 10^{-3}$ & 1.02 & $9.140\cdot 10^{-5}$ & 1.98 & $3.432\cdot 10^{-7}$ & 3.91\\
      1024 & $1.240\cdot 10^{-3}$ & 1.01 & $2.371\cdot 10^{-5}$ & 1.95 & $2.497\cdot 10^{-8}$ & 3.78\\
    \end{tabular}
    \caption{Energy differences and observed orders for Problem~2 at
    $\eps=10^{-5}$ on Bakhvalov--Shishkin meshes (top) and Bakhvalov meshes (bottom).}
    \label{tab:conv-e2-m1}
  \end{table}
  The observed orders on the Bakhvalov--Shishkin meshes approach $p$
  for both problems. The Bakhvalov results also support the
  $\ord{N^{-p}}$ bound. The rates above three for cubic elements in
  Problem~2 are observed over the refinements shown.

\section{Conclusion}
  The reformulation of convection--diffusion problems with multiple
  commensurate shifts as local transmission problems enables a
  characterisation of reduced solvability and an exact solution
  decomposition for variable coefficients. The interior layers have
  amplitudes of order at most $\eps$, which can be further reduced
  when their leading profiles vanish. Under coercivity, a common
  mesh-resolution condition yields parameter-uniform energy-norm
  estimates of arbitrary fixed polynomial degree. The numerical
  experiments illustrate the different interior-layer structures and
  the predicted convergence rates.

\paragraph{Use of AI.}

  The author used ChatGPT (GPT-6.2 Sol, OpenAI) as an aid in exploring mathematical arguments,
  reviewing references, and revising the exposition and \LaTeX{} source of this paper.
  The author reviewed the resulting material and takes responsibility for the mathematical
  claims, references, and final text.

  \bibliographystyle{plainurl}
  \bibliography{lit}
\end{document}